\documentclass[11pt,reqno]{amsart}
\ifdefined\pdfminorversion\pdfminorversion=7\fi
\usepackage[letterpaper,margin=1in]{geometry}
\usepackage[T1]{fontenc}
\usepackage{lmodern}
\usepackage{amsmath,amssymb,amsthm,booktabs,array,longtable,hyperref,microtype,graphicx,tikz,placeins,float}
\usepackage{caption}
\hypersetup{colorlinks=true,linkcolor=blue,urlcolor=blue,citecolor=blue,
pdftitle={Handlebodies for Akhmedov's Fake Quadrics},
pdfauthor={Selman Akbulut, Anar Akhmedov, Eylem Zeliha Yildiz}}
\usetikzlibrary{arrows.meta,positioning,calc,shapes.geometric}
\newcommand{\Z}{\mathbb Z}
\newcommand{\Int}{\operatorname{int}}
\newtheorem{theorem}{Theorem}[section]
\newtheorem{proposition}[theorem]{Proposition}
\newtheorem{lemma}[theorem]{Lemma}
\newtheorem{corollary}[theorem]{Corollary}
\theoremstyle{remark}

\title[Handlebodies for Akhmedov's fake quadrics]{Handlebodies for Akhmedov's Fake Quadrics}

\author{Selman Akbulut}
\address[Selman Akbulut]{Director, G\"okova Geometry Topology Institute, Akyaka Mahallesi, Mehmet G\"okoval{\i} Sokak, No.~53, Ula, Mu\u{g}la, T\"urkiye}
\email{akbulut.selman@gmail.com}

\author{Anar Akhmedov}
\address[Anar Akhmedov]{School of Mathematics, University of Minnesota, 355 Vincent Hall, 206 Church Street SE, Minneapolis, MN 55455, USA}
\curraddr[Anar Akhmedov]{Visiting Scholar, Department of Mathematics, Harvard University}
\email{akhmedov@umn.edu}

\author{Eylem Zeliha Y{\i}ld{\i}z}
\address[Eylem Zeliha Y{\i}ld{\i}z]{Scientific staff, G\"okova Geometry Topology Institute, Akyaka Mahallesi, Mehmet G\"okoval{\i} Sokak, No.~53, Ula, Mu\u{g}la, T\"urkiye}
\email{eylemyildiz@gokovagt.org}
\date{December 7, 2026}
\newif\ifshowplates
\newcommand{\plateref}[1]{\hyperlink{plate-#1.2}{Plate~#1}}
\newcommand{\drawplate}[5]{%
  \ifshowplates
    \begin{figure}[!htbp]
      \centering
      \pdfbookmark[2]{Plate #1. #2}{plate-#1}%
      \includegraphics[#3]{#4}\par\medskip
      \begin{minipage}{.95\linewidth}\small
        \textsc{Plate #1.} #5
      \end{minipage}
    \end{figure}
  \fi}

\newcommand{\PoleHandles}{%
  \drawplate{1}{The two pole handles}
    {page=1,width=.97\linewidth,height=.66\textheight,keepaspectratio}{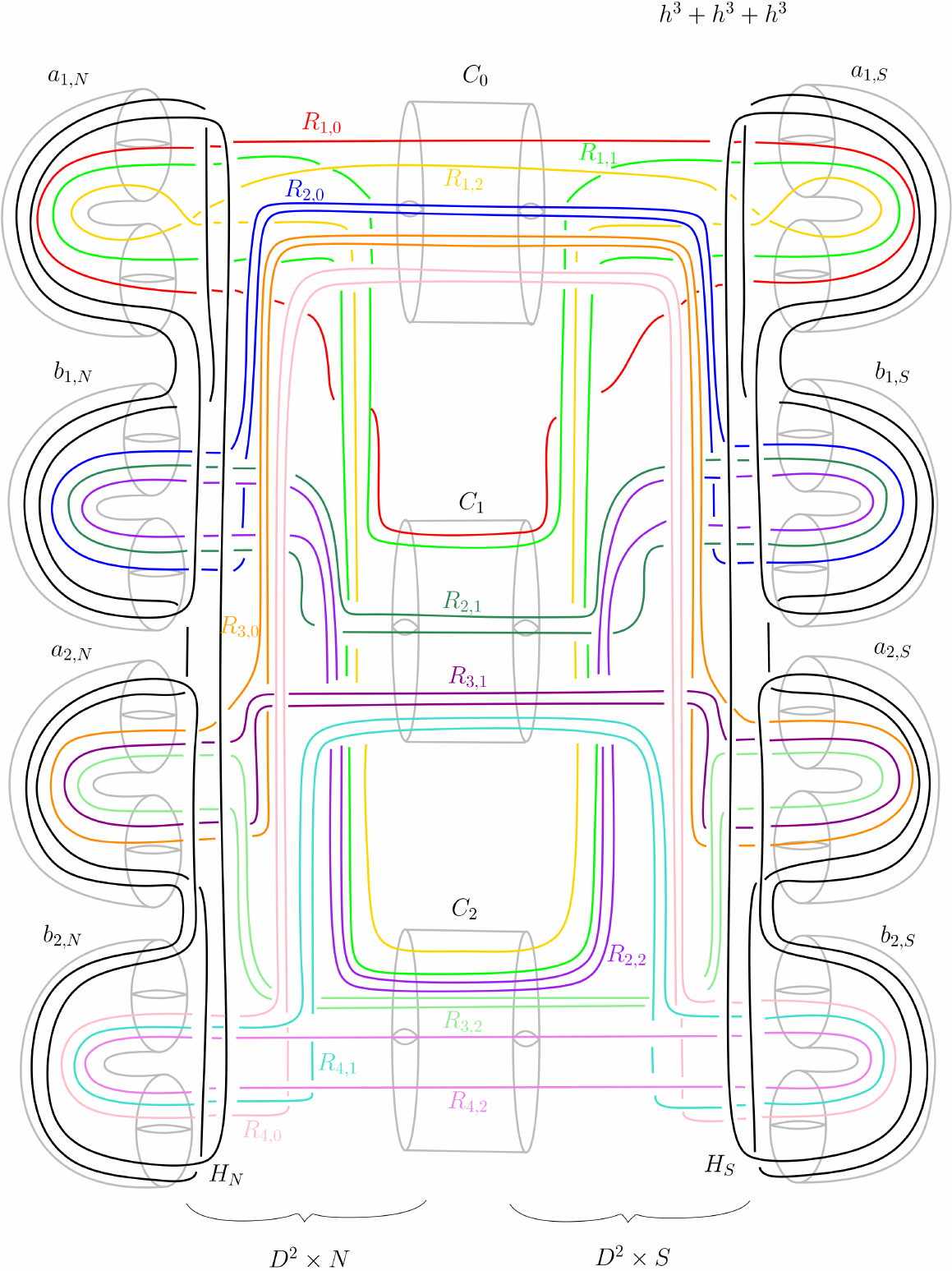}
    {\textit{The two pole handles.} The four-dimensional handle decomposition of $M_{2,3}$ has two $0$-handles, $D^2\times N$ and $D^2\times S$. The connecting $1$-handles are $C_0,C_1,C_2$. The colored curves are the twelve $R_{i,j}$. The two handles $H_N,H_S$ close the copies of the punctured base.}}
    
  \newcommand{\ProductBlocks}{%
   \drawplate{2}{The product attaching blocks}
   {page=1,width=.66\linewidth,keepaspectratio}{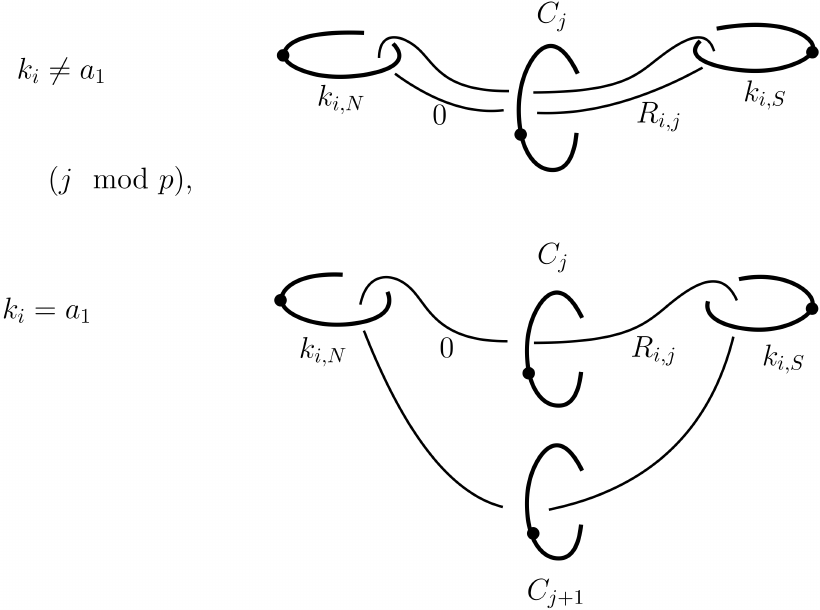}
   {\textit{The product attaching blocks.} The two local blocks for $R_{i,j}$, with $j$ taken modulo $p$. For $k_i=a_1$ the attaching curve meets $C_j$ and $C_{j+1}$ as in the lower panel.}}

\newcommand{\ConnectingCancellation}{%
  \drawplate{3}{After the connecting cancellation}
    {page=1,width=.97\linewidth,height=.66\textheight,keepaspectratio}{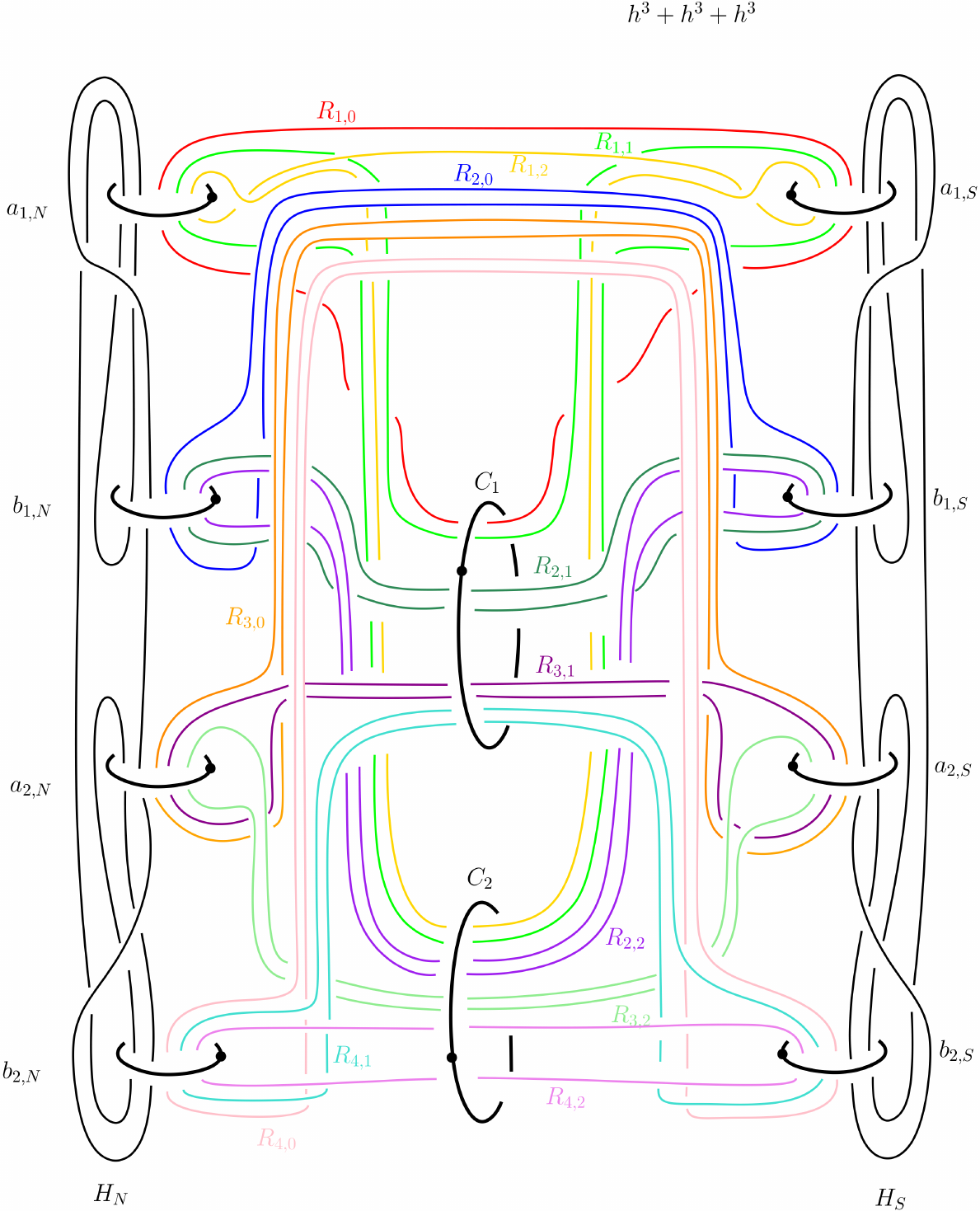}
    {\textit{After the connecting cancellation.} After cancelling $C_0$ with the northern $0$-handle, we draw the $1$-handles of $M_{2,3}$ in dotted-circle notation. Ten $1$-handles and fourteen $2$-handles remain at this stage.}}

\newcommand{\SouthernCancellations}{%
  \drawplate{4}{The four southern cancellations}
    {pagebox=mediabox,trim=6bp 58bp 6bp 30bp,clip,width=.99\linewidth,height=.68\textheight,keepaspectratio}{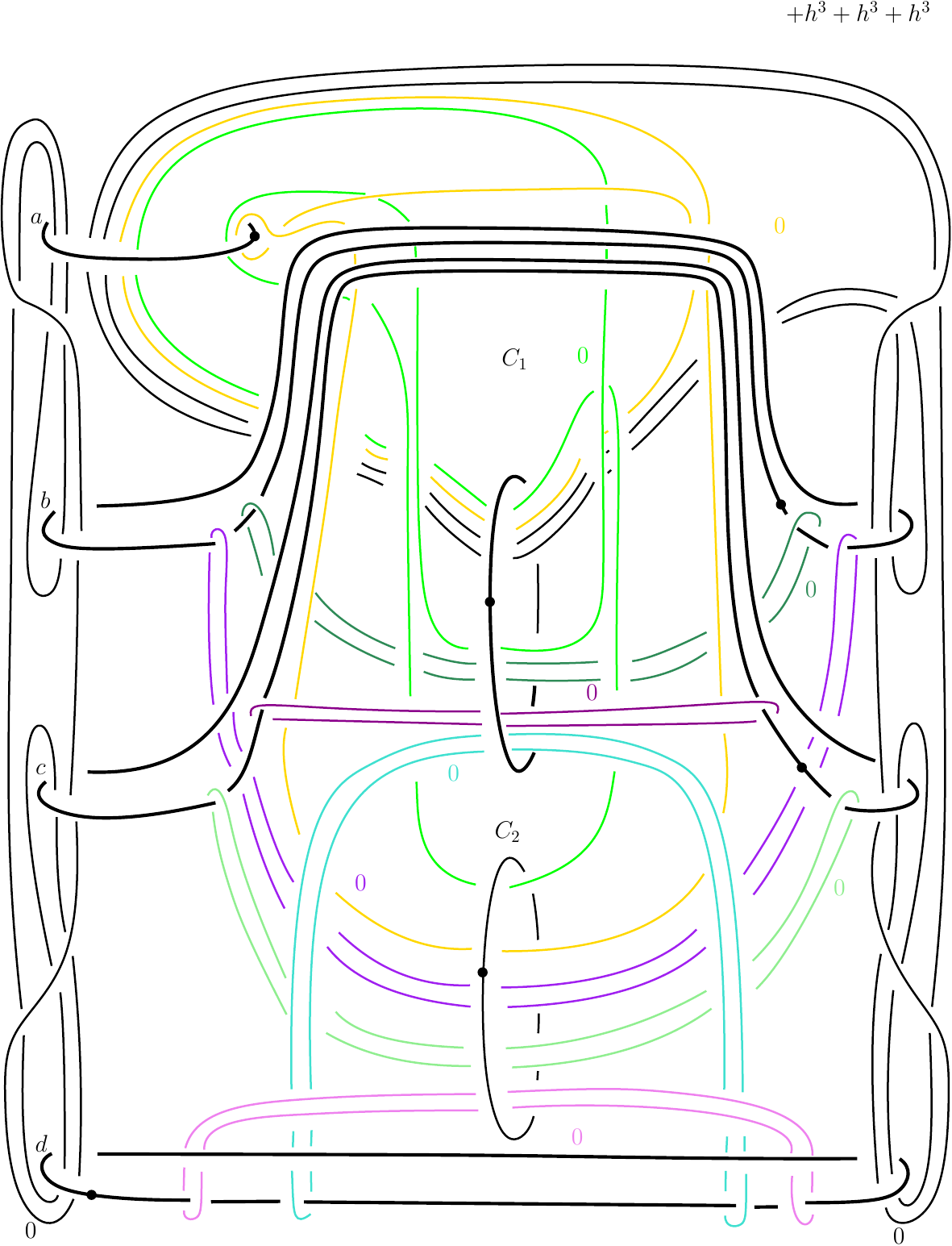}
    {\textit{The four southern cancellations.} Cancel the southern $1$-handles $a_S,b_S,c_S,d_S$ of \plateref{2} against $R_{1,0},R_{2,0},R_{3,0},R_{4,0}$, respectively. The connecting $1$-handles $C_1$ and $C_2$ remain.}}

\newcommand{\ReducedComplement}{%
  \drawplate{5}{Cancellation of the second connecting handle}
    {pagebox=mediabox,trim=6bp 58bp 6bp 5bp,clip,width=.99\linewidth,height=.68\textheight,keepaspectratio}{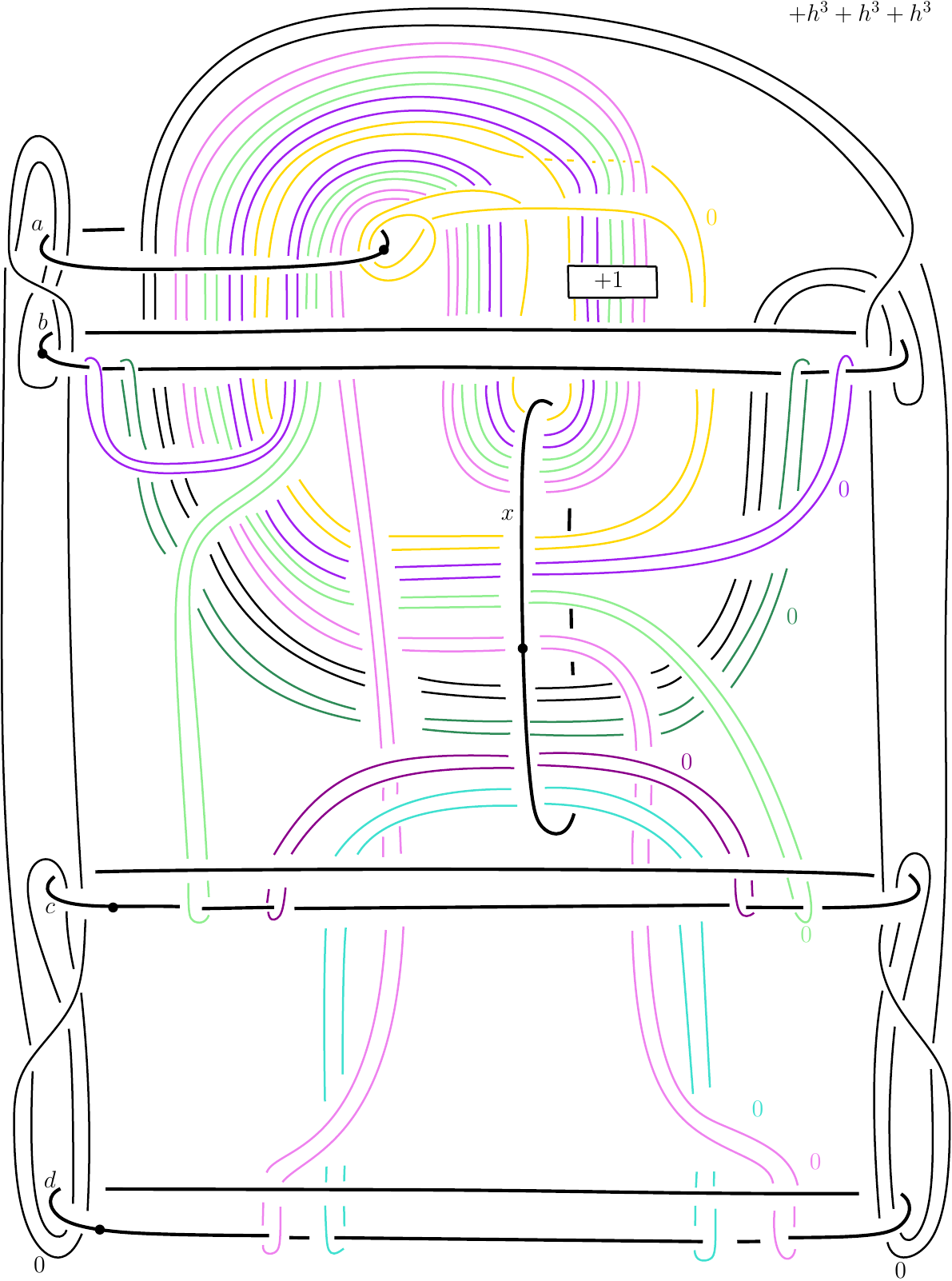}
    {\textit{Cancellation of $C_2$.} To cancel $C_2$ against the green $2$-handle $R_{1,1}$ of \plateref{3}, slide each other attaching circle over $R_{1,1}$ once for each passage through $C_2$. The green curve has blackboard framing $-1$. The box marked $+1$ denotes the positive full twist that gives the zero-framed parallels used in the slides. As in Proposition~\ref{prop:piecefive}, the labels $a,b,c,d,x$ stand for $a_N,b_N,c_N,d_N,C_1$, respectively.}}

\newcommand{\AlphaInDouble}{%
  \drawplate{6}{The curve alpha in the double}
    {pagebox=mediabox,trim=6bp 58bp 6bp 5bp,clip,width=.99\linewidth,height=.68\textheight,keepaspectratio}{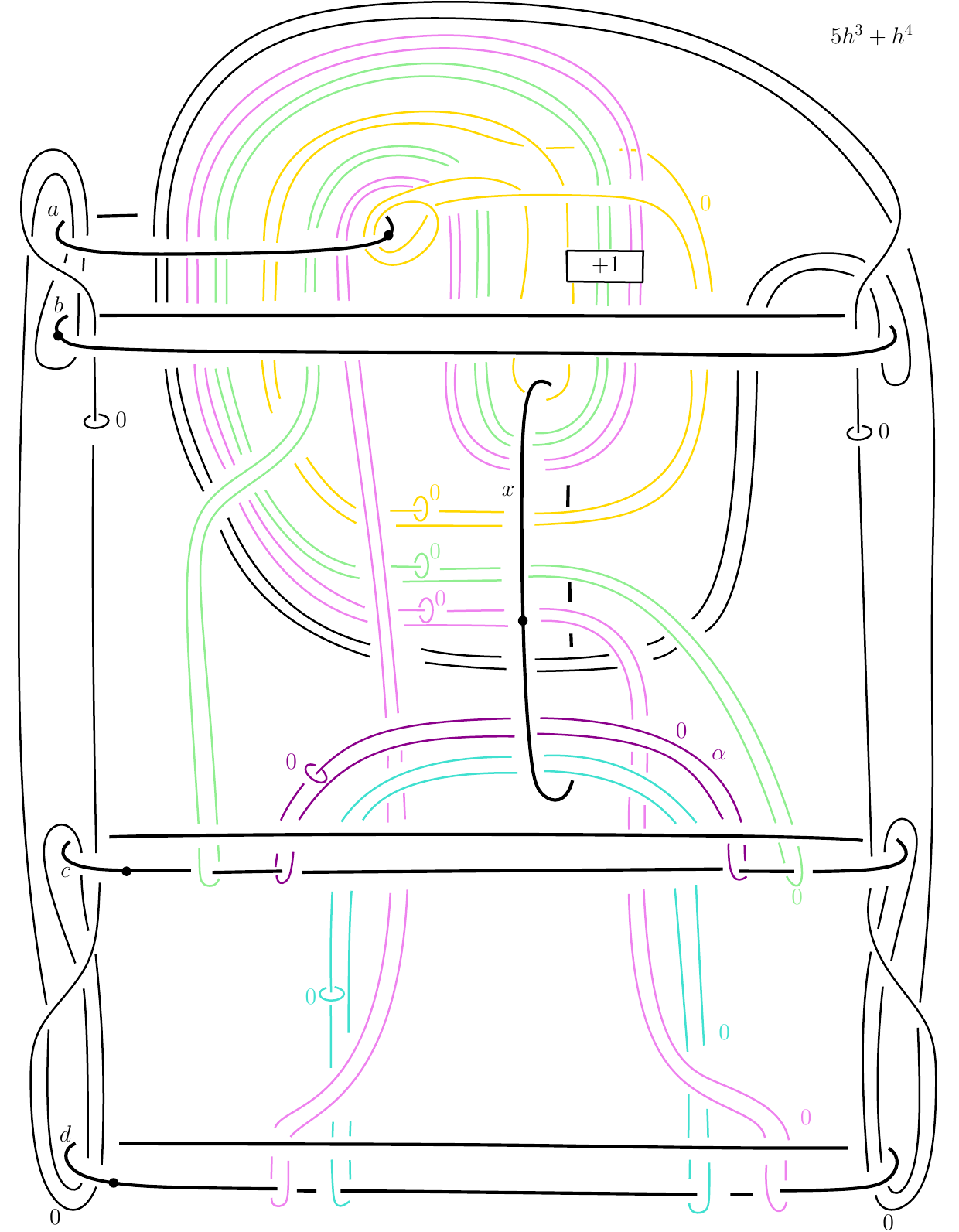}
    {\textit{The curve $\alpha$ in the double.} The violet attaching circle comes from $R_{3,1}$ in \plateref{2}.}}

\newcommand{\SlidesInDouble}{%
  \drawplate{7}{The curve 3 alpha in the double}
    {pagebox=mediabox,trim=6bp 58bp 6bp 5bp,clip,width=.99\linewidth,height=.68\textheight,keepaspectratio}{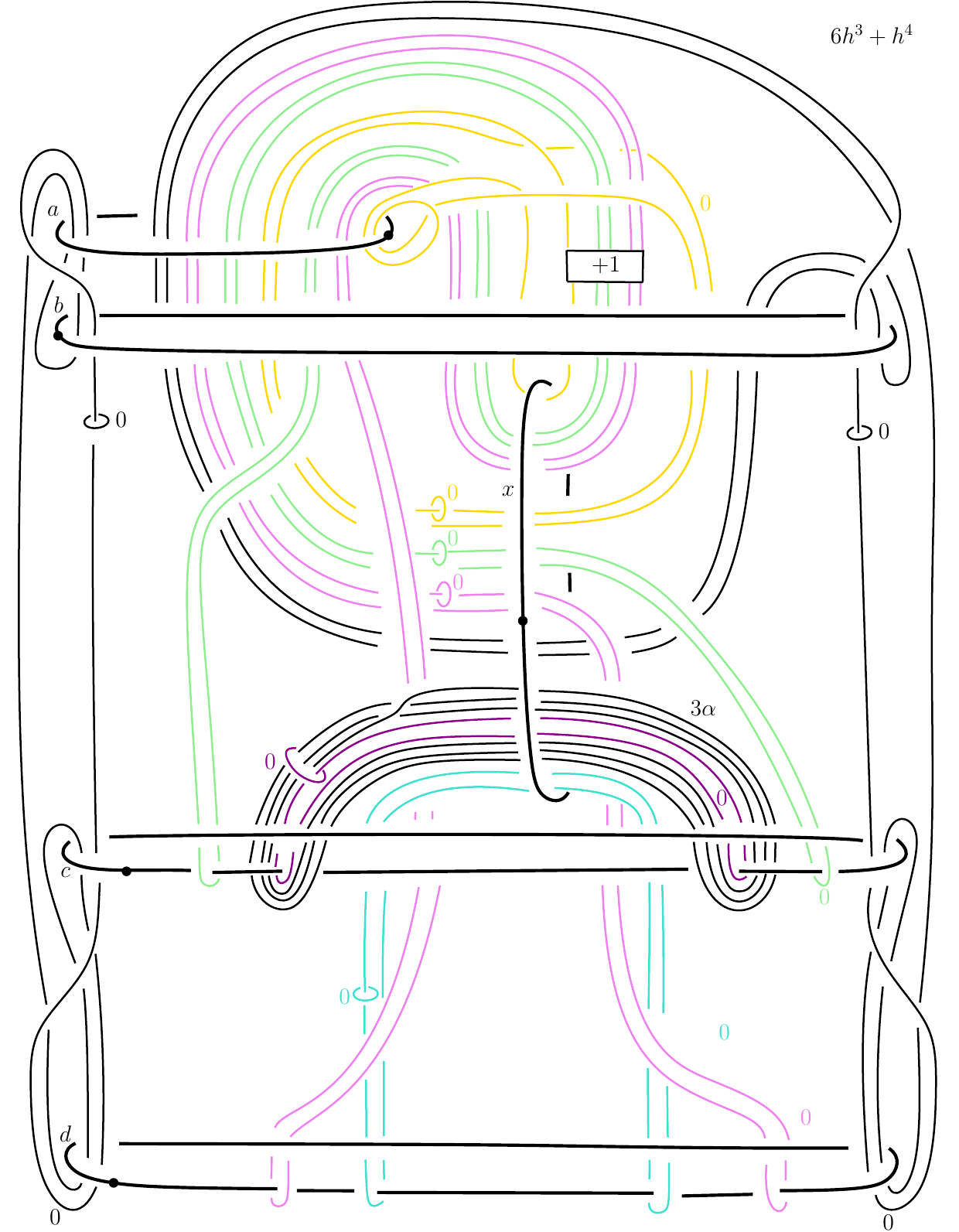}
    {\textit{The curve $3\alpha$ in the double.} After the addition of a cancelling $2/3$ pair and three slides, the resulting attaching circle is labeled $3\alpha$. The black attaching circle labeled $3\alpha$ has framing zero. The diagram has six $3$-handles and one $4$-handle.}}

\showplatestrue

\begin{document}
\begin{abstract}
We give minimal handle decompositions of the cyclic multisection complements $M_{g,p}$ for $g,p\geq2$. Their handle counts $(1,2g+1,3+2(g-1)(p-1),1,0)$ attain the Betti-number bounds over every prime field of characteristic dividing $p$. Gluing two copies of $M_{2,3}$ by any orientation-reversing boundary diffeomorphism gives a decomposition with counts $(1,6,14,6,1)$. For two previously constructed families of pairwise nonhomeomorphic symplectic four-manifolds with the rational cohomology ring of $S^2\times S^2$, we obtain uniform handle bounds. We also compute the rank and deficiency of the complement groups. For the identity doubles we give a description as finite quotients of products of surfaces, compute their integral homology and identify the sphere surgery induced by the last $3$-handle.
\end{abstract}
\maketitle
\ifshowplates\raggedbottom\fi

\section*{Introduction}

Akhmedov's construction of symplectic four-manifolds with the rational
cohomology ring of $S^2\times S^2$ starts with cyclic braided multisections
in ruled surfaces~\cite{cyclic}. The complements have incompressible
boundary and can be glued along multisections of the same genus.
Suitable gluings give the symmetric and mixed families of symplectic
fake quadrics studied in~\cite{AY,I}. These manifolds are aspherical
and symplectically minimal, and their integral first homology
distinguishes the members of each family.

We determine the minimal absolute handle counts of the complements
$M_{g,p}$. The same decomposition attains the homological lower
bounds in every index over each prime field of characteristic dividing
$p$. Gluing two copies of $M_{2,3}$ along any orientation-reversing
boundary diffeomorphism gives a closed manifold admitting a handle
decomposition with counts $(1,6,14,6,1)$. The same method gives uniform
handle bounds for the mixed family.

The product charts determine the attaching maps and their normal framings. For $M_{2,3}$ they exhibit two $2/3$ cancellations in which only the $2$-handles $R_{2,1}$ and $R_{2,2}$ are slid. Figures~\ref{fig:upper-green} and~\ref{fig:upper-purple} trace the attaching sphere of the remaining $3$-handle. For the closed sums, we turn one complement upside down
and transport its relative attachments by the boundary gluing.

The identity doubles provide a second application of the complement
decompositions. In Section~\ref{sec:identity-doubles} we identify them
as flat surface bundles, compute their homology, and obtain minimal
handle decompositions. We also describe the sphere surgery that
distinguishes the double of a complement from the double of its
two-handle part.

\section{Cyclic multisections and their complements}
Let $\Sigma_g$ have generators $a_1,b_1,\ldots,a_g,b_g$ and oriented
polygon word $\prod_{i=1}^g[a_i,b_i]$. Choose a smooth map
$u:\Sigma_g\to S^1$ with $u_*(a_1)=-1$ and zero on the other
generators. In an equatorial coordinate $z\in S^1\subset S^2$, put
\[
 F_{g,p}=\{(x,z)\in\Sigma_g\times S^2:z^p=u(x)\},\qquad
 M_{g,p}=(\Sigma_g\times S^2)\setminus\Int\nu F_{g,p},
 \quad g\geq2,\ p\geq2.
\]
The projection $F_{g,p}\to\Sigma_g$ is a connected cyclic $p$-fold cover of
genus $G=1+p(g-1)$. Removing equal small round disks about the $p$ equatorial
points in each sphere fiber gives the $p$-holed sphere $P_p$.

Write $r_p$ for rotation of $S^2$ through $2\pi/p$ and
$\chi_p=-u_*\bmod p$. The bundle has the flat model
\[
 M_{g,p}=(\widetilde\Sigma_g\times P_p)/\pi_1(\Sigma_g),\qquad
 \gamma(x,v)=(\gamma x,r_p^{\chi_p(\gamma)}v).
\]
Indeed, if $U$ is a real lift of the argument of $u$, the map
$(x,v)\mapsto(\rho(x),R_{U(x)/p}v)$ is invariant under this
action and identifies the deleted disks with those around the roots.
Here $\rho$ is the universal covering and $R_\theta$ is axial rotation.
The north and south poles give sections of the complement bundle.

Fix one reference root $z_0$. Over the root cover, rotation by
$z/z_0$ trivializes the pulled-back complement bundle. On the chosen
cuff this gives the boundary marking
\[
 \partial M_{g,p}=F_{g,p}\times S^1=\Sigma_G\times S^1.
\]
The normal frame is given by the oriented equatorial tangent and
its transverse vector. This is a specific product marking, with no
surface-dependent normal-circle twist. To check its inclusion map,
choose a path from the north pole to the reference cuff and rotate
that entire path by $z/z_0$ along each root-cover loop. It gives a
homotopy from the boundary lift at fixed normal angle to the
pole-section lift. Thus surface columns acquire no meridian terms.

\PoleHandles

Use two pole disks $N,S$ and $p$ bands $c_j$, $j\in\mathbb Z/p$,
from $N$ to $S$ as a handle decomposition of $P_p$.
Rotation sends $c_j$ to $c_{j+1}$.
\ifshowplates
\plateref{1} shows the whole diagram for $M_{2,3}$. At each pole
one sees the four base handles, and the three connecting handles
correspond to the three bands of the fiber.
\fi

\ifshowplates To draw $M_{g,p}$, use the same two pole handles and
repeat the local patterns of \plateref{7}. \fi
At each pole place a copy of the $2g$ base 1-handles, in polygon
order, and join the poles by $C_0,\ldots,C_{p-1}$ in cyclic order.
Write $k_{2r-1}=a_r$, $k_{2r}=b_r$ for $1\leq r\leq g$.
For each $k_i$ and each $j\in\mathbb Z/p$, start at the northern pole,
pass through $k_{i,N}$ and $C_j$, then through $k_{i,S}$ in reverse.
If $k_i\ne a_1$, return through $C_j$ in reverse. For $k_i=a_1$,
return through $C_{j+1}$ in reverse, with the index taken modulo $p$.
Thus the product rectangle $R_{i,j}$ has attaching path
\[
 k_{i,N}c_j k_{i,S}^{-1}c_{j+\delta_i}^{-1},
 \qquad \delta_1=1,\quad \delta_i=0\ (i\ne1),
\]
where $c_j$ denotes passage through $C_j$.

\ProductBlocks

Attach $H_N$ and $H_S$ along the polygon word at the respective poles.
For each band attach the 3-handle $\mathsf T_j$, the product of the
base-closing disk with the core interval of the band underlying $C_j$.
There are $2g$ base 1-handles at each pole, $p$ connecting 1-handles,
$2gp$ rectangles, two closing 2-handles, and one 3-handle per band.
The initial counts are therefore
\[
 (h_0,h_1,h_2,h_3,h_4)=(2,4g+p,2+2gp,p,0).
\]

To read $\pi_1(M_{g,p})$ from this diagram, take $C_0$ as a maximal tree
in the 1-skeleton. The other 1-handles give the generators. Set $c_0=1$
in the $2gp$ rectangle words and adjoin the polygon words of $H_N$
and $H_S$ as the two remaining relators.

These products specify embedded attaching maps and framings.
For base-band coordinates $(s,t)$ and fiber-band coordinates $(v,w)$,
use $(s,v)$ as core coordinates and $(t,w)$ as normal coordinates.
Place base feet in polygon order and fiber feet in cyclic order,
and retain the resulting product collars when rounding corners.
The face pairing over $a_1$ is $r_p$; positive passage through that
base handle has the inverse angular shift. On the pole disks its
coordinate map is $z\mapsto e^{-\epsilon_P2\pi i s/p}z$,
$0\leq s\leq1$, with $\epsilon_N=1$, $\epsilon_S=-1$.
Transport the normal vectors by its derivative. Other base bands
use the identity. Across $C_j$, match the positive northern angular
normal with the negative southern angular normal. The closing
trivialization has zero lifted rotation: the forward and backward
paths cancel in every commutator. All framings and higher attaching
maps below refer to these product charts, rather than only to the
displayed words.

\begin{theorem}\label{thm:minimalcomplement}
The complement $M_{g,p}$ admits an absolute handle decomposition with counts
\[
(h_0,h_1,h_2,h_3,h_4)
=(1,\,2g+1,\,3+2(g-1)(p-1),\,1,\,0).
\]
These counts are simultaneously minimal in each index among absolute
handle decompositions of $M_{g,p}$.
\end{theorem}

In particular, put $M=M_{2,3}$. Its boundary is identified with
$\Sigma_4\times S^1$ by the normal-bundle trivialization just specified.

\begin{theorem}\label{thm:main}
For every orientation-reversing boundary diffeomorphism
$\phi:\partial M_L\to\partial M_R$, the closed manifold
$M_L\cup_\phi M_R$ admits a handle decomposition with counts
\[
(h_0,h_1,h_2,h_3,h_4)=(1,6,14,6,1).
\]
\end{theorem}

For comparison with the previously constructed examples~\cite{I}, write
\[
Z_m^{3,3}=M_L\cup_{\phi_m}M_R,
\qquad \phi_m(x,z)=(f_m(x),\overline z),\qquad m\geq1.
\]
We use the term
\emph{Akhmedov's fake quadrics} for these symplectic sums with the rational
cohomology ring of $S^2\times S^2$; no complex structure is assumed.

\begin{corollary}\label{cor:uniformfamily}
The manifolds $Z_m^{3,3}$, $m\geq1$, admit handle decompositions with
counts $(1,6,14,6,1)$ and are pairwise nonhomeomorphic.
\end{corollary}
\begin{proof}
The count follows from Theorem~\ref{thm:main}. The first homology computed in~\cite{AY} and recovered for the marked gluing in~\cite[Theorem~1.1]{I} is
\[
H_1(Z_m^{3,3};\Z)\cong(\Z/3)^2\oplus\Z/(3m).
\]
Its order is $27m$, which distinguishes the manifolds.
\end{proof}

For the mixed family $Z_m^{2,4}$ of~\cite{AY,I}, the pieces are
$M_{3,2}$ and $M_{2,4}$, both with boundary $\Sigma_5\times S^1$.
\begin{corollary}\label{cor:mixedfamily}
The manifolds $Z_m^{2,4}$, $m\geq1$, admit handle counts
$(1,8,16,6,1)$ and $(1,6,16,8,1)$. The members of this family
are pairwise nonhomeomorphic.
\end{corollary}
\begin{proof}
Theorem~\ref{thm:minimalcomplement} gives counts $(1,7,7,1)$ for
$M_{3,2}$ and $(1,5,9,1)$ for $M_{2,4}$. Gluing the first absolute
decomposition to the relative dual of the second gives
$(1,8,16,6,1)$, by the same boundary-marked assembly used in the
proof of Theorem~\ref{thm:main}. Turning the resulting closed
decomposition upside down gives $(1,6,16,8,1)$. For these examples, the homology formula of~\cite{I},
\[
H_1(Z_m^{2,4};\Z)\cong(\Z/2)^2\oplus\Z/(4m)
\]
has order $16m$, which distinguishes the manifolds.
\end{proof}

For the asphericity, symplectic minimality and rational cohomology of
these sums, see~\cite{I}.

For $Z=Z_1^{3,3}$, Proposition~\ref{prop:nineteen} uses a genus-ten
cut system and the relative product spheres to give the alternative
counts $(1,6,19,11,1)$.

For this relative construction, the left absolute counts are
$(2,11,14,3)$. Its boundary is identified after attaching the three
3-handles. On the right use the decomposition relative to the entire
boundary. By duality~\cite{AkBook} the right relative counts are
$(0,3,14,11,2)$, giving assembled counts $(2,14,28,14,2)$.
Canceling the 1-handle $C_0$ joining the two 0-handles gives
\begin{equation}\label{eq:counts}
(1,13,28,14,2).
\end{equation}

\subsection{The two marked pieces and the boundary identification}
\begin{figure}[tbp]\centering
\includegraphics[width=.88\linewidth]{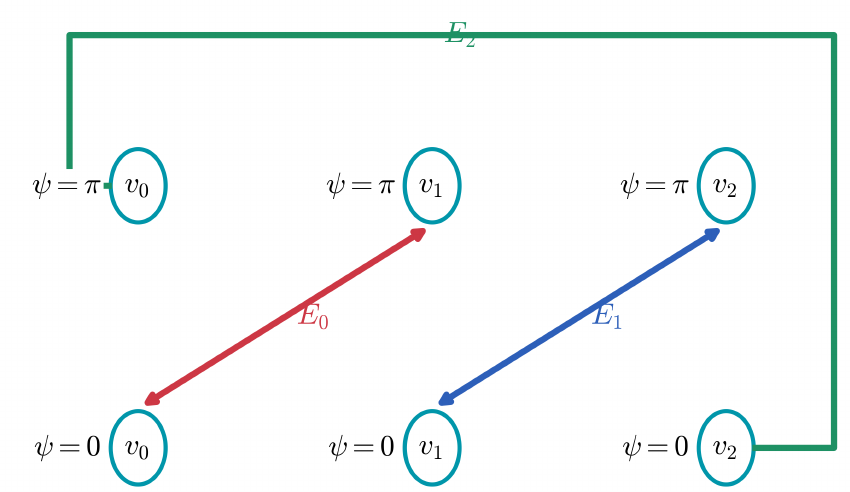}
\caption{The six relative 1-handle feet, with $v_j=V_{-j}$. The endpoints of $E_j$ are $(V_{-j},0)$ and $(V_{-(j+1)},\pi)$. The foot coordinates are $(x,y,u)$, with pulled-back frame $(x,y,-u)$.}
\label{fig:relative-feet}
\end{figure}

Figures~\ref{fig:relative-piece} and~\ref{fig:relative-feet} show the right relative fiber and its attaching balls.
Use the cut-and-glue marking of~\cite[Sections~3.1 and~4.1]{I} on
both copies. At the sheet-zero basepoint, the marked torus $T_0$
has generators $(a^3,b)$; the generators of $T_{r+1}$ project to
$(a^rca^{-r},a^rda^{-r})$ for $r=0,1,2$, with the sheet stems
of that marking. In these coordinates the surface map is
\[
 f_1=(\mathcal E_2\mathcal E_1\mathcal E_2\mathcal E_0)
 (\mathcal L_{3,1}\mathcal U_{2,-1}\mathcal U_{1,1}\mathcal U_{0,1}),
\]
where the rightmost map is applied first. A small regular neighborhood of the three vertex patches and the lifted tree joining them is a disk. Choose the twists and exchanges to be supported outside this disk. Their based representatives therefore retain the specified endpoints and attaching-ball charts. Here
$\mathcal U_{j,c}(A_j,B_j)=(A_j,B_jA_j^c)$ and
$\mathcal L_{j,c}(A_j,B_j)=(A_jB_j^c,B_j)$.
We use the following based Hurwitz convention for the exchanges:
with $h_j=[A_j,B_j]$,
\[
\begin{aligned}
\mathcal E_j(A_j)&=A_{j+1},&\mathcal E_j(B_j)&=B_{j+1},\\
\mathcal E_j(A_{j+1})&=h_{j+1}^{-1}A_jh_{j+1},&
\mathcal E_j(B_{j+1})&=h_{j+1}^{-1}B_jh_{j+1}.
\end{aligned}
\]
For a geometric representative of an exchange, use a corridor in
the planar core joining the two adjacent torus patches and disjoint
from the protected disk. In a rescaled corridor, take two hole disks
of radius $1/4$, with moving centers
\[
 c_0(t)=m+2e^{\varepsilon\pi i t},\qquad
 c_1(t)=m-2e^{\varepsilon\pi i t},\quad 0\leq t\leq1.
\]
Let $\rho$ be a smooth cutoff equal to one on $[0,1/4]$ and zero
on $[1/2,\infty)$. The planar vector field
\[
 X_t(z)=\sum_{r=0}^1\rho(|z-c_r(t)|)\dot c_r(t)
\]
translates each moving disk without rotating its parametrization.
The two supports are disjoint. Extend the flow over each attached
torus by its fixed moving coordinates, and by the identity outside
the corridor. Choose the sign $\varepsilon$ and the access stems
to give the displayed based Hurwitz action. This fixes a representative
without an additional twist of either cuff. The twists $\mathcal U$
and $\mathcal L$ use the corresponding oriented annular collar maps.
Normal vectors are transported by the derivatives of these maps,
not reset to a new surface normal after the exchange.

Thus the source-to-target permutation is $(3,0,2,1)$, with blocks
$(U_1,U_1,U_{-1},L_1)$. The based representatives fix the boundary identification used below.

The right-hand relative attachments are transported to the left boundary by
\[
 \phi_1^{-1}(v,e^{i\psi})=(T(v),e^{-i\psi}),\qquad T=f_1^{-1}.
\]
The full embedded graph and its normal ribbons are transported together.
The cap ribbons and the parametrized 1-handle feet are carried by the same
boundary map. The normal circle is reversed, with no additional
surface-dependent circle twist.

If a change of presentation induces boundary identifications
$\beta_i:\partial\widetilde M_i\to\partial M_i$, the gluing of the changed
pieces must instead be written
\[
 \widetilde\phi=\beta_R^{-1}\phi_1\beta_L.
\]
At each cancellation we carry the normal framings through the induced
boundary identification. Section~\ref{sec:framings} describes this
transport for the dual handles.

For $(g,p)=(2,3)$ we write $a,b,c,d$ for the generators $a_1,b_1,a_2,b_2$,
respectively. Their product $2$-handles are $R_{1,j},\ldots,R_{4,j}$.

\ConnectingCancellation

\subsection*{A reduced presentation of the complement}
\begin{proposition}\label{prop:piecefive}
The complement $M_{2,3}$ admits a handle decomposition with counts
$(1,5,9,3)$. After choosing the base paths specified below, its
surviving 1-handles are $a,b,c,d,x$, and the nine 2-handle attaching
words are
\[
\begin{array}{c|l}
 R_{1,2}&a^2xa^{-1}xa^{-1}x\\
 R_{2,1},R_{2,2}&[b,x],\ [b,y]\\
 R_{3,1},R_{3,2}&[c,x],\ [c,y]\\
 R_{4,1},R_{4,2}&[d,x],\ [d,y]\\
 H_N&[a,b][c,d]\\
 H_S&[x^{-1}a,b][c,d],
\end{array}
\qquad y=axa^{-1}x.
\]
Here $[u,v]=uvu^{-1}v^{-1}$. The product charts supply the normal framings.
\end{proposition}
\begin{proof}
\SouthernCancellations

Cancel $C_0$ with the northern 0-handle as in
Appendix~\ref{app:polar-merge}. Its core gives a base path between
the two vertices, so $C_0=1$ in the based words. The resulting
diagram\ifshowplates\ (\plateref{2})\fi\ has counts $(1,10,14,3)$.
The four circles $R_{1,0},\ldots,R_{4,0}$ each pass once through
their corresponding southern 1-handle $a_S,b_S,c_S,d_S$ and miss
the other three. Clear the remaining strands and cancel these four
pairs, carrying the framing annuli and the three higher attaching maps.

Write $a=a_N$, $b=b_N$, $c=c_N$, $d=d_N$ and $x=C_1$.
The first canceling curve reads $a a_S^{-1}x^{-1}$ and the other
three read $k k_S^{-1}$ for $k=b,c,d$. Hence
\[
 a_S=x^{-1}a,\qquad b_S=b,\qquad c_S=c,\qquad d_S=d.
\]
\ReducedComplement

Six 1-handles and ten 2-handles remain\ifshowplates\ (\plateref{3})\fi.
The green curve $R_{1,1}$ reads $a x a_S^{-1} C_2^{-1}$ and
passes once through $C_2$. Slide the other strands through $C_2$
over this curve along its framed parallels and cancel the pair.
\ifshowplates The $+1$ twist box in \plateref{4} records the framing
correction for these parallels. \fi
A positive passage through $C_2$ is thereby replaced by the path
\[
 y=a x a_S^{-1}=a x a^{-1}x .
\]
These five $1/2$ cancellations also occur in
Proposition~\ref{prop:geometricseven}.

Read the reduced diagram\ifshowplates\ (\plateref{4})\fi\ using
the indicated base path and the orientations of the product rectangles.
For example, the four successive passages of $R_{3,1}$ are
$c,x,c^{-1},x^{-1}$, giving $[c,x]$. For $R_{1,2}$ the original
path is $a C_2 a_S^{-1} C_0^{-1}$, since $2+1=0$ modulo three.
It now reads
\[
 a y a^{-1}x=a^2 x a^{-1}x a^{-1}x .
\]
For $k=b,c,d$ the two surviving rectangles give $[k,x]$ and
$[k,y]$. The closing circles follow the polygon word at each
pole, with $a$ at the north pole and $x^{-1}a$ at the south pole.
This gives the nine words in the table. The diagram has one
0-handle, the five 1-handles $a,b,c,d,x$, seven rectangle
2-handles and the two closing 2-handles. All three 3-handles
remain, giving $(1,5,9,3)$.
\end{proof}

The same diagram gives a presentation of $\pi_1(M_{2,3})$.
Its five 1-handles freely generate the fundamental group of the
1-handlebody. Each attaching circle imposes the corresponding word
of Proposition~\ref{prop:piecefive} as a relator, and attaching the
three 3-handles preserves the fundamental group.
Proposition~\ref{prop:grouprankdeficiency} below shows how to omit
$[b,x]$ and $[b,y]$.

Before canceling $C_0$, eight product-handle strands run
through it; these must be carried through the connecting collar.
At each of the next four steps, two surviving product circles and
two passages of $H_S$ run through the 1-handle to be canceled.
Before canceling $C_2$, the surviving circle $R_{1,2}$ passes through
it once, and $R_{2,2},R_{3,2},R_{4,2}$ each pass through it twice.
Thus seven passages must be cleared at this last step. In all these
counts the canceling circle itself is excluded. The order and
framing of the parallel replacement arcs must be retained; free
reduction of the resulting words does not perform the required
framed isotopy.

The exponent-sum matrix of the nine words has a single nonzero
entry, the coefficient $3$ of $x$ in $R_{1,2}$. It gives
$H_1(M_{2,3};\Z)\cong\Z^4\oplus\Z/3$.
The handle counts give $\chi(M_{2,3})=1-5+9-3=2$.
For the symmetric gluing we retain the induced boundary identification,
including the effect of the three 3-handle attachments.

\subsection{Minimal decompositions of the complements}\label{sec:minimal-reduction}
Use the cyclic multisection complement and product handle decomposition
defined at the start of Section~1, where
$g\geq2$ and $p\geq2$. Write
\[
 \mathcal K=\{a_1,b_1,\ldots,a_g,b_g\},\qquad
 a=a_1,\quad b=b_1.
\]
The product 2-handles are $R_{i,j}$, for $k_i\in\mathcal K$ and
$j\in\mathbb Z/p$, and the closing 2-handles are $H_N,H_S$.
The connecting 1-handles are $C_j$. A lower-case $c_j$ in an
attaching path denotes passage through $C_j$.
The product 3-handle $\mathsf T_j$ has core
$D^2_B\times I_j$, where $D^2_B$ is the base-closing disk and $I_j$
is the core of the fiber band indexed by $j$.

\begin{lemma}\label{lem:complement-homology}
The complement defined in Section~1 has integral homology
\[
\begin{aligned}
 H_1(M_{g,p};\Z)&=\Z^{2g}\oplus\Z/p,\\
 H_2(M_{g,p};\Z)&=\Z^{1+2(g-1)(p-1)}\oplus\Z/p,\\
 H_3(M_{g,p};\Z)&=H_4(M_{g,p};\Z)=0.
\end{aligned}
\]
\end{lemma}
\begin{proof}
Let $V=H_1(P_p;\Z)=\Z^p/\langle(1,\ldots,1)\rangle$,
with $R$ the cyclic permutation of the peripheral classes.
Then $\ker(R-1)=0$ and $\operatorname{coker}(R-1)=\Z/p$.
For the first assertion, if a vector is invariant modulo the diagonal,
its successive differences are a common integer; summing them gives
zero, so that integer is zero and the vector itself is diagonal.
For the second, the coinvariant relations identify all $p$ generators,
and their sum is zero.

The cellular complex of the base with coefficients in $V$ is
\[
 V\xrightarrow{d_2}V^{2g}\xrightarrow{d_1}V.
\]
Only the $a_1$ component of $d_1$ is nonzero, where it is $R-1$.
Only the $b_1$ component of $d_2$ is nonzero, again $R-1$, up to
sign and an invertible power of $R$. This follows by tracing the
four sides of the first commutator; all other generators act trivially.
Consequently
\[
 H_0(\Sigma_g;V)=\Z/p,\quad
 H_1(\Sigma_g;V)=V^{2g-2}\oplus\Z/p,\quad
 H_2(\Sigma_g;V)=0.
\]
In the homology spectral sequence of the complement bundle, the
fiber has only rows zero and one. The only possible differential
is $d_2:H_2(\Sigma_g;\Z)\to H_0(\Sigma_g;V)$.
The pole section lifts the base fundamental class and forces this
differential to vanish. In degrees one and two the filtration
quotients from the base are $H_1(\Sigma_g;\Z)$ and
$H_2(\Sigma_g;\Z)$, respectively. Both are free, so the extensions
split. The stated groups follow.
There are no surviving terms in degrees three or four.
\end{proof}

\begin{figure}[!tbp]\centering
\includegraphics[width=\linewidth,height=.84\textheight,keepaspectratio]{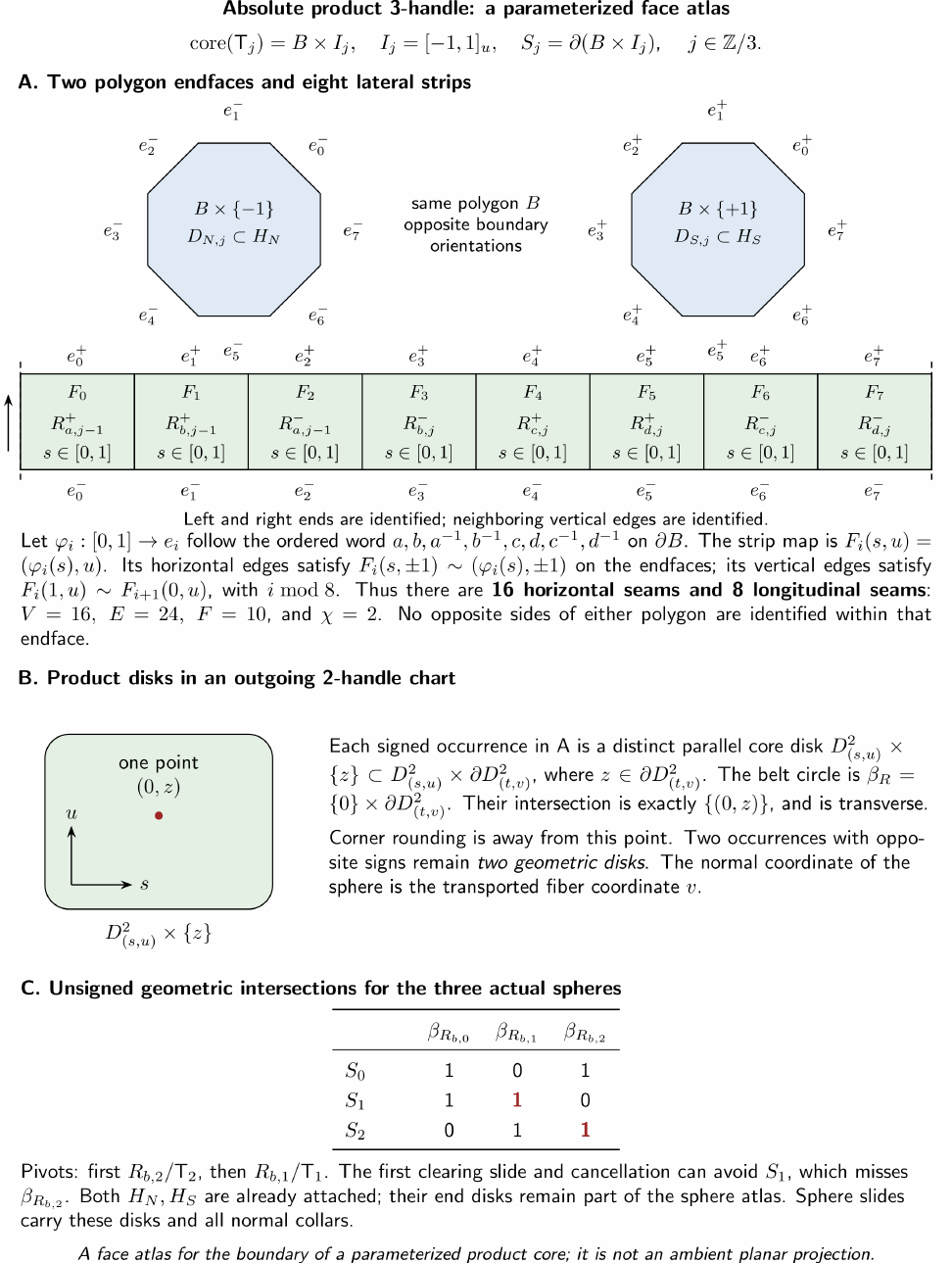}
\caption{Parameterized face atlas of $S_j=\partial(B\times I_j)$,
with indices modulo three. The two endfaces and eight lateral strips
have sixteen horizontal and eight longitudinal seams. Each indicated
core-parallel disk meets its belt circle once. In the atlas
$(a,b,c,d)=(k_1,k_2,k_3,k_4)$, and $\beta_{b,j}$ is the belt circle of
$R_{2,j}$. The fiber core and normal coordinates labeled $(u,v)$
correspond to $(v,w)$ in Section~1. The table records the geometric
intersections used in the cancellations.}
\label{fig:absolute-product-sphere-atlas}

\end{figure}

\begin{lemma}\label{lem:absolute-product-pivots}
The attaching sphere of $\mathsf T_j$ meets the belt circles of
$R_{2,j-1}$ and $R_{2,j}$ once each, and meets no other $R_{2,r}$
belt circle. Consequently the pairs
\[
 (R_{2,p-1},\mathsf T_{p-1}),\quad
 (R_{2,p-2},\mathsf T_{p-2}),\quad\ldots,\quad
 (R_{2,1},\mathsf T_1)
\]
can be canceled in this order. These moves preserve every remaining
2-handle attaching map in the boundary of the 0- and 1-handles.
\end{lemma}
\begin{proof}
Use the product-face attaching maps defined in Section~1, before
any lower-handle cancellations. Figure~\ref{fig:absolute-product-sphere-atlas} gives the genus-two, degree-three face atlas. The sphere
\[
 \partial(D^2_B\times I_j)
 = (\partial D^2_B\times I_j)\cup
   (D^2_B\times\partial I_j)
\]
has two closing faces in $H_N,H_S$. Subdivide its lateral face by
the ordered sides of the base polygon. Starting on band $j$, positive
passage through $a_1$ changes the index to $j-1$, and negative passage
restores $j$. The first commutator therefore gives
faces in
\[
 R_{1,j-1},\quad R_{2,j-1},\quad
 R_{1,j-1},\quad R_{2,j},
\]
with the opposite orientations on the two $a$ occurrences.
Every later commutator uses only its own base-generator product
handles. Thus there is exactly one $R_{2,j-1}$ face and exactly one
$R_{2,j}$ face, with no further $b$ face.

Each of these faces gives a geometric intersection. In a product 2-handle with core coordinates $(s,u)$ and
normal coordinates $(t,v)$, each such face becomes a parallel core
disk in its outgoing boundary. Identifying the rounded core and
normal squares with $D^2\times D^2$, that disk is
$D^2\times\{z\}$ for one $z\in\partial D^2$. It meets the belt
circle $\{0\}\times\partial D^2$ transversely once. The transported
product collars carry the same normal coordinate through each
face pairing. In particular, the two distinct $b$ faces just
listed give precisely the asserted belt-circle intersections.

Proceed in decreasing order of $j$, from $p-1$ to $1$.
Place $R_{2,j}$ last among the remaining 2-handles and $\mathsf T_j$
first among the remaining 3-handles. The sphere of $\mathsf T_j$ meets
the belt circle of $R_{2,j}$ once, so this pair cancels by geometric
handle cancellation~\cite{AkBook}. Use the relative cancellation
in a neighborhood of that sphere and belt circle. For $1\leq i<j$,
the sphere of $\mathsf T_i$ misses this belt circle, since its
$b$ faces have indices $i-1,i$. Choose closed product collars of the later pivot spheres
disjoint from the sphere of $\mathsf T_j$ and from the belt circle of
$R_{2,j}$. Take the support of the boundary surgery for the geometric
cancellation in a sufficiently small neighborhood of this canceling
sphere and belt circle. The boundary identification is the identity on
the protected collars. In particular, the retained belt-circle germs
at their intersections with the later spheres stay in their original
product charts. Transport the
other 3-handle attachments, including $\mathsf T_0$, through the
resulting boundary identification. The retained 2-handles precede
the canceled pair, so their original attaching maps are unchanged.
\end{proof}

\begin{proof}[Proof of Theorem~\ref{thm:minimalcomplement}]
The product decomposition has counts
\[
 (2,\,4g+p,\,2+2gp,\,p).
\]
First perform the $p-1$ upper cancellations of
Lemma~\ref{lem:absolute-product-pivots}. Cancel $C_0$ with the northern
0-handle and carry all remaining attaching maps through the induced
boundary identification. Use its core as the base path, so that
$c_0=1$ in the resulting based attaching paths.

For each $k_i\in\mathcal K$, the curve $R_{i,0}$ passes exactly once
over the southern base 1-handle $k_{i,S}$ and misses every other
southern base 1-handle. These are boundaries of the specified
embedded product rectangles. Cancel the $2g$ pairs
$k_{i,S}/R_{i,0}$. Before each cancellation, clear the other passages
using ordered parallels of the complementary arc, carrying their
product-framing annuli. The complementary arc uses only the
northern handle $k_{i,N}$ and, for $i=1$, the handle $C_1$.
The former $C_0$ passage lies in the joining region of the 0-handle. Thus these replacements introduce no
passage through another southern base handle or through any
$C_r$ with $r\geq2$. All the listed pairs remain geometric
canceling pairs as the sequence proceeds.

Write $a=a_N$ and $x=c_1$. The based substitutions are
\[
 a_S=x^{-1}a,\qquad k_S=k_N\quad(k\ne a).
\]
For $1\leq j\leq p-2$, the rotating product attachment therefore
has path
\[
 R_{1,j}:
 a\,c_j\,a^{-1}x\,c_{j+1}^{-1}.
\]
It has exactly one passage through $C_{j+1}$. The assertion is
geometric: its original product rectangle has that single side,
and all replacements made so far use lower connecting indices.
Cancel $C_2/R_{1,1}$, then $C_3/R_{1,2}$, and continue through
$C_{p-1}/R_{1,p-2}$. At the $j$th step, the complementary arc of
the canceling circle uses only $a,C_1,\ldots,C_j$. Clearing other
passages through $C_{j+1}$ consequently introduces no future
connecting handle. This proves the induction. Use ordered disjoint
framed parallels in the product collars for each clearing move,
and transport the remaining 3-handle attaching sphere through
every induced boundary diffeomorphism. The last rotating handle
$R_{1,p-1}$ is retained. If $p=2$, this last sequence is empty.

The initial 0/1 cancellation removes one handle of each index.
The lower sequence removes $2g+p-2$ handles of indices one and two,
and the upper sequence removes $p-1$ handles of indices two and
three. Hence
\[
\begin{aligned}
h_1&=4g+p-1-(2g+p-2)=2g+1,\\
h_2&=2+2gp-(p-1)-(2g+p-2)
     =3+2(g-1)(p-1),\\
h_3&=p-(p-1)=1.
\end{aligned}
\]
No 4-handle is introduced.

For any prime $\ell$ dividing $p$, Lemma~\ref{lem:complement-homology}
and the universal coefficient theorem give
\[
 (b_0,b_1,b_2,b_3,b_4)(M_{g,p};\mathbb F_\ell)
 =\bigl(1,\,2g+1,\,3+2(g-1)(p-1),\,1,\,0\bigr).
\]
In particular, the nonzero third Betti number comes from
$\operatorname{Tor}(H_2(M_{g,p};\mathbb Z),\mathbb F_\ell)$.
The handle chain complex over $\mathbb F_\ell$ has one generator
for each handle. Thus every absolute handle decomposition has at
least $b_i$ handles of index $i$. The displayed decomposition
attains these bounds simultaneously, proving the claim.
\end{proof}

\subsection*{The two upper cancellations in degree three}
\begin{figure}[!htbp]
\centering
\includegraphics[width=\linewidth,height=.76\textheight,keepaspectratio]{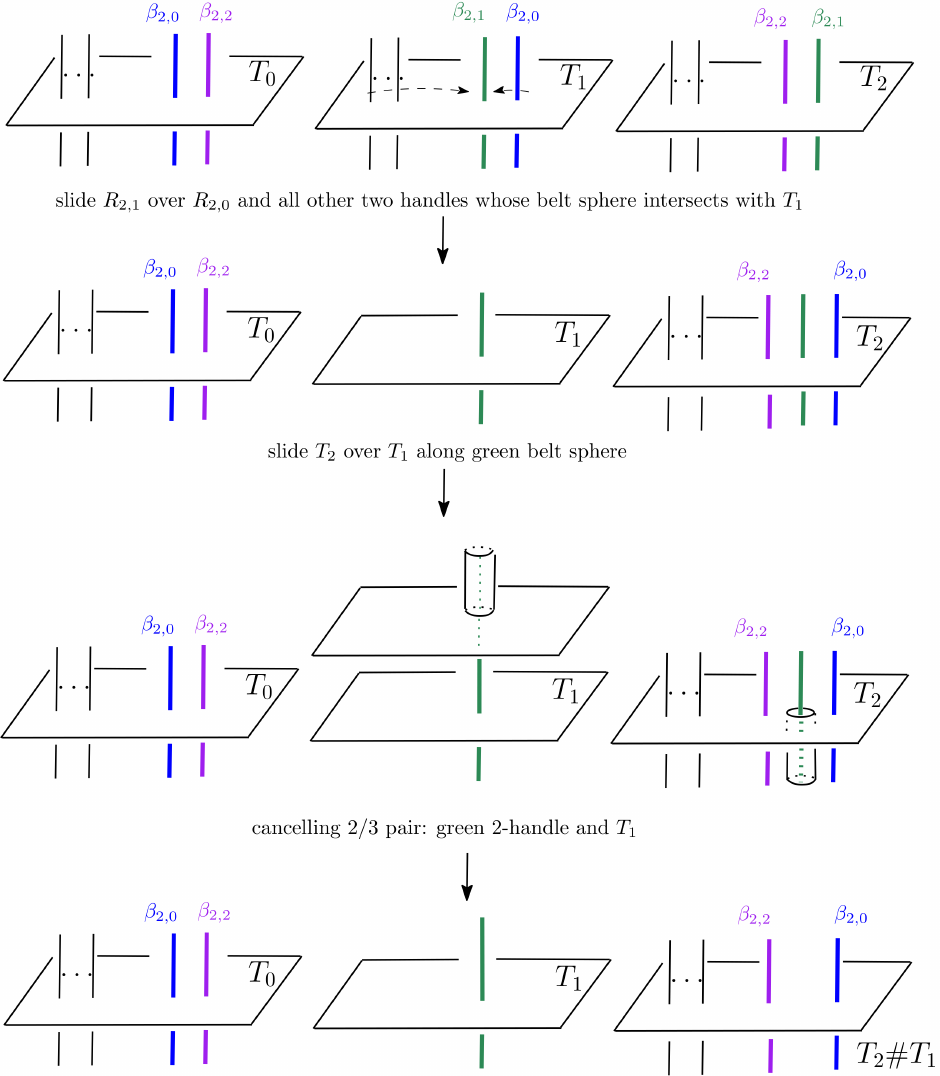}
\caption{The first cancellation in $M_{2,3}$. Read from top to bottom. The green belt circle belongs to $R_{2,1}$. Sliding $\mathsf T_2$ over $\mathsf T_1$ gives the sphere labeled $T_2\#T_1$. In the last row the green circle and $T_1$ mark the pair to be removed.}
\label{fig:upper-green}
\end{figure}

\begin{figure}[!htbp]
\centering
\includegraphics[width=\linewidth,height=.76\textheight,keepaspectratio]{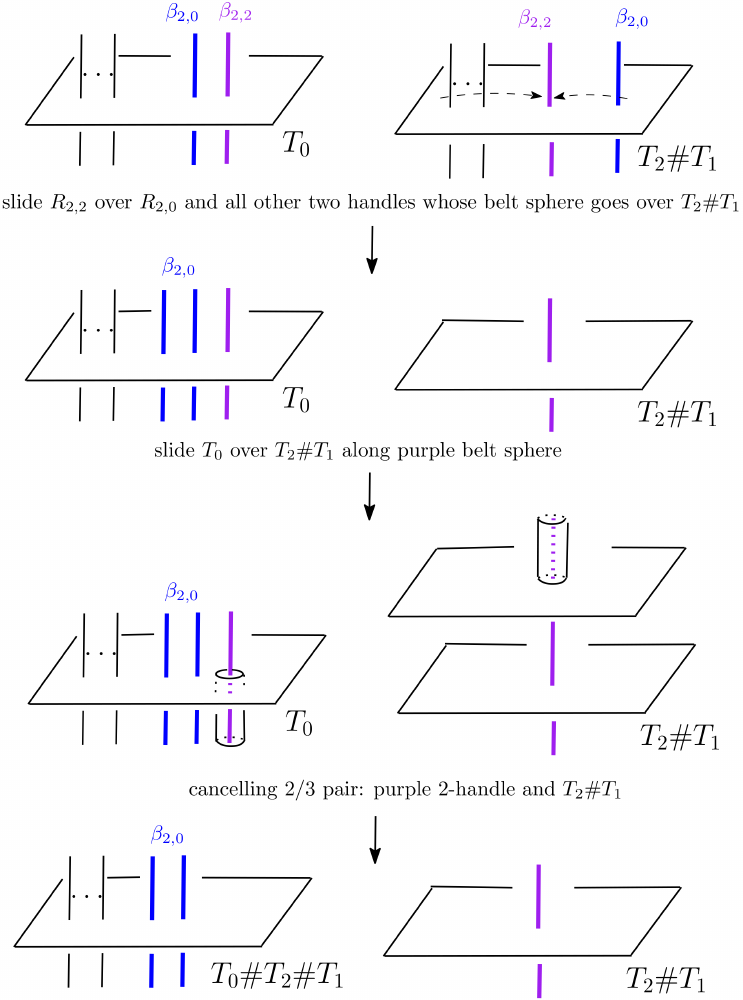}
\caption{The second cancellation. The purple belt circle belongs to $R_{2,2}$. Sliding $\mathsf T_0$ over the $3$-handle with sphere $S_2\#S_1$ gives the sphere labeled $T_0\#T_2\#T_1$. In the last row the purple circle and $T_2\#T_1$ mark the pair to be removed. The blue belt circle belongs to $R_{2,0}$.}
\label{fig:upper-purple}
\end{figure}

For $M_{2,3}$ we can also cancel the pairs in increasing order of the band index. Write $S_j$ for the attaching sphere of $\mathsf T_j$ and $\beta_{i,j}$ for the belt circle of $R_{i,j}$. The sheets labeled $T_j$ in Figures~\ref{fig:upper-green} and~\ref{fig:upper-purple} depict patches of $S_j$. The symbol $\#$ denotes the tube introduced by a $3$-handle slide.

Start with $S_1$. Its two $b$-faces meet $\beta_{2,0}$ and $\beta_{2,1}$ once each. Keep the intersection with $\beta_{2,1}$ (green). Slide $R_{2,1}$ over $R_{2,0}$ and over the other $2$-handles whose belt circles meet $S_1$, once for each intersection to be cleared. The slide bands follow arcs on $S_1$ from these intersections to the green circle, using the product parallels. In the dual picture this clears the other belt circles from $S_1$. Slide $\mathsf T_2$ over $\mathsf T_1$ along the green circle. The resulting sphere $S_2\#S_1$ misses that circle, and the slid $R_{2,1}$ cancels with $\mathsf T_1$ (Figure~\ref{fig:upper-green}).

The sphere $S_2\#S_1$ meets $\beta_{2,2}$ (purple) once. Slide $R_{2,2}$ over $R_{2,0}$ and over the other $2$-handles whose belt circles meet $S_2\#S_1$, clearing all but the purple intersection. Slide $\mathsf T_0$ over the $3$-handle with sphere $S_2\#S_1$ along the purple circle. The slid $R_{2,2}$ now cancels with that $3$-handle. The sole remaining $3$-handle attaches along the transported sphere $S_0\#(S_2\#S_1)$ (Figure~\ref{fig:upper-purple}).

Only $R_{2,1}$ and $R_{2,2}$ move in the $2$-handle slides, and both are subsequently canceled. Every other attaching circle keeps its original position and framing, including $R_{2,0}$, over which both slides pass. The tubed sphere specifies the remaining $3$-handle.

The two upper cancellations change the counts from $(2,11,14,3)$ to $(2,11,12,1)$. Canceling $C_0$ and the four southern pairs gives $(1,6,8,1)$, and canceling $C_2$ with $R_{1,1}$ gives $(1,5,7,1)$. The seven surviving $2$-handles are
\[
 R_{1,2},\quad R_{3,1},\ R_{3,2},\quad R_{4,1},\ R_{4,2},\quad H_N,\ H_S.
\]
Both closing handles are attached before the upper cancellations. Carry their framed attachments and the remaining $3$-handle sphere through the lower cancellations.

\begin{proof}[Proof of Theorem~\ref{thm:main}]
Theorem~\ref{thm:minimalcomplement} gives each copy of $M_{2,3}$ an
absolute decomposition with counts $(1,5,7,1,0)$. Turn the right-hand
one upside down, relative to its entire boundary. Its counts are
$(0,1,7,5,1)$. Let
$\beta_i:\partial\widetilde M_i\to\partial M_i$ be the boundary
identifications induced by the cancellations. Attach the right relative
handles to the left piece using
\[
\widetilde\phi=\beta_R^{-1}\phi\beta_L.
\]
This gives the prescribed closed gluing, with counts
\[
(1,5,7,1,0)+(0,1,7,5,1)=(1,6,14,6,1).
\]
Attach the relative decomposition to the boundary of the left
complement after its remaining 3-handle. To order the assembled
handles by index, consider an adjacent inversion with indices $i>j$.
In the intermediate three-manifold the index-$j$ attaching sphere
and the index-$i$ belt sphere have dimensions $j-1$ and $3-i$.
Their sum is less than three, so the attaching sphere can be
isotoped off the belt sphere and the two handles interchanged.
Carry all later attaching maps through the induced boundary
identification at each interchange.
\end{proof}

For $m=1$, $\chi=4$ and $H_1=(\Z/3)^3$ (Appendix~\ref{app:homology}).
Poincar\'e duality gives the mod-three Betti numbers $(1,3,8,3,1)$.
The closed handle counts are upper bounds.

\subsection{The complement group}
We use deficiency to mean the maximum of the number of generators
minus the number of relators among finite presentations.
\begin{corollary}\label{cor:generalgroup}
For $g\geq2$ and $p\geq2$,
\[
\operatorname{rank}\pi_1(M_{g,p})=2g+1,
\qquad
\operatorname{def}\pi_1(M_{g,p})=2(g-1)(2-p).
\]
\end{corollary}
\begin{proof}
Choose a prime $\ell$ dividing $p$. The first mod-$\ell$ Betti number
is $2g+1$, a lower bound for the number of group generators.
The decomposition of Theorem~\ref{thm:minimalcomplement} supplies
that many generators and $q=3+2(g-1)(p-1)$ relators.
The $p$-fold cover associated to the cyclic base monodromy is
$\Sigma_{1+p(g-1)}\times P_p$: in the flat model, the monodromy
restricts to the identity on the kernel of $\chi_p$. Its factors are aspherical,
so $M_{g,p}$ is aspherical and its homology is group homology.
For any finite presentation of $G=\pi_1(M_{g,p})$ with $r$ generators
and $s$ relators, the presentation complex $K$ has the same first
homology as $G$. Attaching cells of dimension at least three to $K$
to form a $K(G,1)$ gives a surjection
$H_2(K;\mathbb F_\ell)\to H_2(G;\mathbb F_\ell)$. Consequently
\[
r-s=b_1(K;\mathbb F_\ell)-b_2(K;\mathbb F_\ell)
\leq (2g+1)-q=2(g-1)(2-p).
\]
The presentation supplied by the minimal handle decomposition attains
this bound, proving both assertions.
\end{proof}

\begin{proposition}\label{prop:grouprankdeficiency}
The group $\pi_1(M_{2,3})$ has rank five and deficiency $-2$.
With $y=axa^{-1}x$, it has the presentation
\[
\left\langle a,b,c,d,x\ \middle|\ 
\begin{array}{c}
a^2xa^{-1}xa^{-1}x,\\
{}[c,x],\ [c,y],\ [d,x],\ [d,y],\\
{}[a,b][c,d],\ [x^{-1}a,b][c,d]
\end{array}\right\rangle.
\]
\end{proposition}
\begin{proof}
The seven words survive the two upper and five lower cancellations.
To compare with the nine words read from the diagram in
Proposition~\ref{prop:piecefive}, put $C=[c,d]$
and $u=axa^{-1}=yx^{-1}$. The four relations involving $c,d$
imply that $C$ commutes with $x,y,u$. The first closing relation
gives $[a,b]=C^{-1}$ and hence $aba^{-1}=C^{-1}b$. Substitution in
the second closing relation gives
\[
1=[x^{-1}a,b]C
 =x^{-1}C^{-1}bxb^{-1}C
 =C^{-1}(x^{-1}bxb^{-1})C.
\]
Thus $[b,x]=1$. Also $bab^{-1}=Ca$, so
\[
bub^{-1}=Caxa^{-1}C^{-1}=CuC^{-1}=u.
\]
It follows that $[b,y]=1$. This recovers both omitted commutator
relations; the converse is immediate from the nine-word presentation.

The rank and deficiency assertions are the case $(g,p)=(2,3)$ of
Corollary~\ref{cor:generalgroup}.
\end{proof}

\section{The relative product handles}
The punctured-sphere fiber is a pair of pants. In the relative
disk-and-band decomposition of the fiber,
its three relative 1-handles $E_j$, $j\in\Z/3$, have cores joining
adjacent boundary circles. The complementary north and south disks give
two relative fiber 2-handles, denoted $\Theta_N$ and $\Theta_S$ after taking
the product with the base 0-handle.

Let $V_r$ denote the sheet-$r$ vertex in the lifted genus-two base graph.
The feet of $E_j$ lie at
\[
(V_{-j},\psi=0),\qquad(V_{-(j+1)},\psi=\pi).
\]
Here $\psi$ is the coordinate on the normal $S^1$ factor. The inverse boundary
gluing fixes the chosen surface patches and reverses $\psi$; this
map is applied to the full attaching charts of the relative 1-handles.

In the marked foot coordinates, the transport is
\[
(v,x,y,u)\longmapsto(v,x,y,-u).
\]
Here $v$ is the core coordinate of the relative 1-handle, $(x,y)$ are the base-disk coordinates, and $u$ is the transverse fiber coordinate. The transport fixes $v,x,y$ and reverses $u$. The symbols $\Theta_N,\Theta_S$ retain the names of the right-hand product cells; normal-circle reversal interchanges their polar images.

Write $k_r$ for the lift of $k\in\{a,b,c,d\}$ starting at $V_r$.
Set $\delta(a)=1$ and $\delta(b)=\delta(c)=\delta(d)=0$. The attaching circles of the twelve relative
product 2-handles are described by the following concatenations of arcs:
\begin{equation}\label{eq:squares}
Q_{k,j}:\quad
T(k_{-j})\,E_{j-\delta(k)}\,T(k_{-(j+1)})^{-1}\,E_j^{-1},
\end{equation}
where $T=f_1^{-1}$ acts on the embedded lifted graph, with endpoints and
base paths retained. The $T(k_r)$ arcs have endpoints on the specified attaching balls,
and the $E_j$ arcs run through the relative 1-handles. Their normal
coordinates are the transported product coordinates $(t,u)$ fixed here.
Choosing base paths gives the corresponding attaching words.

\begin{figure}[tbp]\centering
\includegraphics[width=.88\linewidth]{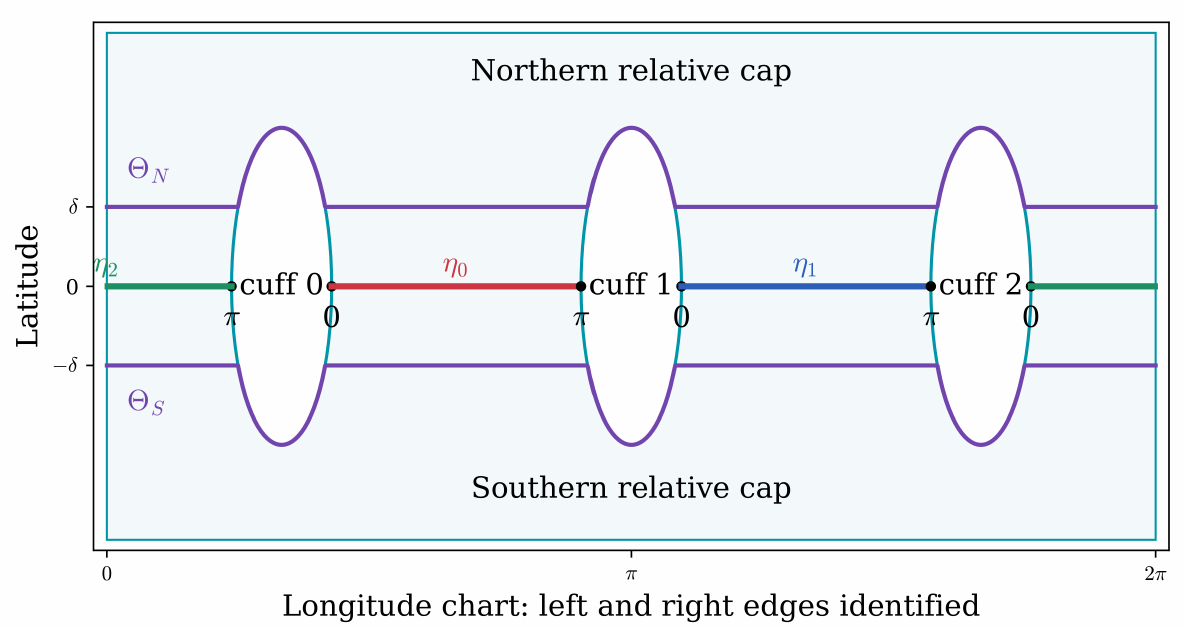}
\captionsetup{width=.94\linewidth}
\caption{The relative fiber chart. The absolute band cocore $\eta_j(v)=c_j(0,v)$ is the core of the relative handle $E_j$. The caps $\Theta_N,\Theta_S$ follow the $u=\pm1$ band edges and complementary cuff arcs. Identify the longitude-chart edges. The twelve product attachments also use the transported lifted base graph. Transport ribbons and normal coordinates by $\phi_1^{-1}$.}
\label{fig:relative-piece}
\end{figure}

We represent a framing by an annulus with the attaching circle as
its core; its boundary curves are framing parallels.

\subsection{The local fiber cancellation}
Let $P$ be the pair of pants, with boundary components $B_0,B_1,B_2$.
The three relative bands $E_0,E_1,E_2$ join the boundary components cyclically.
Their complement consists of the two disks $D_N,D_S$. The closure of
$D_N$ meets each band along exactly one attaching edge. In particular,
its attaching circle meets the belt sphere $S^0$ of $E_2$ in one point.
The relative surface 1/2-handle pair $(E_2,D_N)$ therefore cancels.
The remaining bands $E_0,E_1$ form a tree joining all three boundary
components; cutting $P$ along their cores leaves a disk $D'_S$.
This is a relative decomposition with two 1-handles and one 2-handle.

Taking the product with the base 0-handle disk $D^2_B$ gives the
four-dimensional canceling pair
\[
(D^1\times D^1)\times D^2_B,
\qquad D^2_N\times D^2_B.
\]
The $D^2_B$ factor supplies the normal framing. The boundary gluing
carries the bands, cap and framing together, preserving the single
geometric intersection required for cancellation.

We first clear the other passages through $E_2$ by slides over
$D_N\times D^2_B$, using ordered parallel copies determined by its framing.

The surviving tree is not invariant under the cyclic fiber
monodromy. The other product attachments must therefore be
transported through the cancellation.

\subsection*{The cap attachments}
Base the words at the left southern pole. Orient $E_j$ from cuff $j$ at
$\psi=0$ to cuff $j+1$ at $\psi=\pi$, as in
Figure~\ref{fig:relative-piece}, and choose paths to both feet in the
left southern half of the fiber. Traverse each cap starting along $E_0$.
At cuff $j$ the return from $\pi$ to $0$ follows the lower semicircle
for the transported $\Theta_N$ and the upper semicircle for
$\Theta_S$, since the gluing reverses $\psi$. With these base paths the
lower semicircle contributes the trivial word. Closing the upper semicircle
by the base paths gives a loop which goes from south to north through
$C_{j-1}$ and returns through $C_j$. Its word is $c_{j-1}^{-1}c_j$. Contracting the
tree edge $C_0$ gives
\[
 \Theta_N:\ E_0E_1E_2,\qquad
 \Theta_S:\ E_0c_1 E_1c_1^{-1}c_2 E_2c_2^{-1}.
\]

\section{Seven 1/2-handle cancellations}\label{sec:geometricseven}
We use the embedded product rectangles, relative bands and cap
framings defined above. The attaching circle of each canceling 2-handle meets the belt
sphere of the corresponding 1-handle in one transverse point, the geometric cancellation criterion of~\cite[Section~1.3]{AkBook}.

\begin{proposition}\label{prop:geometricseven}
The marked product and relative decomposition of $Z_1^{3,3}$ admits
seven successive geometric 1/2-handle cancellations. Together with
the right relative 3/4-handle cancellation, these give handle counts
$(1,6,21,13,1)$.
\end{proposition}
\begin{proof}
Place the relative $1$-handles before the absolute $2$- and $3$-handles.
In each interchange, move each foot center off the preceding belt circle
or belt points, then shrink its parametrized ball into the common boundary
collar. Carry the incident strips in this isotopy. Using coordinates $D^1\times D^3$ on $E_j$, let
$S_j=\{0\}\times\partial D^3$ be its belt sphere. The attaching circles of
$R_{1,0},R_{2,0},R_{3,0},R_{4,0}$ are boundaries of the embedded product rectangles defined in Section~1. Each rectangle has exactly one side in its southern base band and avoids the other three southern base bands. These curves therefore go once over $a_S,b_S,c_S,d_S$, respectively.
The complementary arc of $R_{1,0}$ uses only $a_N$ and $C_1$, so replacing the $a_S$ passage of $R_{1,1}$ introduces no $C_2$ passage. The other three replacements do not affect this curve. Its original single $C_2$ passage consequently remains single. These give five geometric cancellations.

Choose protected middle collars of the three $S_j$ before the sequence begins. All five canceling curves lie in the absolute part and avoid these collars. In clearing another passage through a canceling handle,
use the ordered framed parallel of the complementary canceling arc. The replacement bands and cancellation neighborhoods may be
chosen disjoint from the $S_j$. The parametrizations of the relative attaching balls may move, but
their induced motions extend along collars of the $E_j$ while fixing
the belt spheres. Choose disjoint collars of the two ends of each
relative 1-handle and taper each endpoint isotopy to the identity
before reaching its middle. This fixes a neighborhood of the belt
sphere and carries the incident strips and normal fields. The
geometric $E_j$-passage counts of the remaining curves are therefore unchanged.

The attaching circle of $\Theta_N$ therefore still goes over each $E_j$
exactly once. Its unique intersection with $S_2$ cancels
$E_2/\Theta_N$. Before this move, the square $Q_{a,0}$ has
one $E_2$ passage, one $E_0$ passage, and no $E_1$ passage. Replacing
its $E_2$ traverse by the complementary framed arc of the cap introduces
exactly one $E_1$ passage. The transported $Q_{a,0}$ consequently
meets $S_1$ once and cancels $E_1$. Clear all other passages before
each cancellation and carry both boundary components of every framing annulus. At each step keep the canceling component fixed and slide the other passages over ordered disjoint framed parallels of its complementary arc. The finite collection of parallels can be chosen in its product collar.
All intersection counts in this argument are geometric.

The initial counts after the left 0/1-handle cancellation are
$(1,13,28,14,2)$. The seven moves remove seven handles of index one
and seven of index two. Perform the right relative 3/4 cancellation
first, if necessary: it is dual to the right absolute tree
cancellation and does not alter these lower attaching curves.
The resulting counts are $(1,6,21,13,1)$. All higher attaching maps
are transported by the induced boundary diffeomorphisms.
\end{proof}

The canceling pairs occur in the following order:
\begin{center}
\begin{tabular}{ccc}\toprule
Step & 1-handle & 2-handle\\\midrule
1 & $a_S$ & $R_{1,0}$\\
2 & $b_S$ & $R_{2,0}$\\
3 & $c_S$ & $R_{3,0}$\\
4 & $d_S$ & $R_{4,0}$\\
5 & $C_2$ & $R_{1,1}$\\
6 & $E_2$ & $\Theta_N$\\
7 & $E_1$ & $Q_{a,0}$\\\bottomrule
\end{tabular}
\end{center}

\section{The relative attaching curves and 2/3 cancellations}\label{sec:twomore}
Write $S_0=\Sigma_4\setminus\bigcup_{r=0}^2\Int D_r$, where the
$D_r$ are the three vertex disks. Let $H$ be the closed surface of genus ten obtained
from two oppositely oriented copies of $S_0$ by three annuli. The
second copy uses sheet index one less than the first. This is the
double of $S_0$, with one copy marked by the deck transformation.
The relative surface and its product framing were constructed
in~\cite[Theorem~B.1]{I}. We use its compression spheres to identify
the two geometric 2/3 cancellations.
Let $\sigma(V_r)=V_{r+1}$ denote the deck transformation. On the transported surface the shift is $T\sigma^{-1}T^{-1}$, so the paired edges are $T(k_r)$ and $T(k_{r-1})$. No commutation of $T$ with $\sigma$ is assumed.
The twelve lifted graph edges are disjoint properly embedded arcs cutting
$S_0$ into its three lifted polygon disks.

Construct the embedded surface $H$ as follows. Take the pages $\Sigma_4\times\{0,\pi\}$ in the marked incoming boundary and remove the three vertex disks on each. After attaching the relative 1-handles, join the corresponding boundary circles by their equatorial annuli. The annulus through $E_j$ pairs $V_{-j}$ on the first page with $V_{-(j+1)}$ on the second. Give the pages opposite orientations and round the seams in the product collars. Near each $Q_{k,j}$, use core coordinates $(s,v)$ and normal coordinates $(t,u)$. Its annular collar in $H$ is
\[
Q_{k,j}\times[-\epsilon,\epsilon]_t\times\{u=0\}.
\]
The foot maps preserve the $t$ coordinate, and the corner rounding is chosen to preserve this annulus. Thus the tangent field $\partial_t$ gives both the surface framing and the product framing, without additional winding.

\begin{proposition}\label{prop:multicurve}
The twelve product attaching curves $Q_{k,j}$ on the closed surface
$H$ form a disjoint multicurve whose complement consists of three
spheres with eight boundary components each. Compression along these
curves produces three two-spheres. 
\end{proposition}
\begin{proof}
Let $\alpha_{k,r}$ be the twelve proper edge arcs in $S_0$.
Identify $H$ with the boundary of the abstract handlebody $S_0\times I$,
marking its second page by $\sigma^{-1}$ and transporting both markings by $T$.
The two page maps are $T$ and $T\sigma^{-1}$; the prescribed product annuli match their endpoint circles.
Under this boundary identification, the doubled arc
$\partial(\alpha_{k,r}\times I)$ is $Q_{k,j}$, where $r=-j$.
The product disks $\alpha_{k,r}\times I$ are pairwise disjoint.
Cutting along all twelve disks gives the three balls obtained by
multiplying the lifted polygon disks by $I$.
Each polygon has eight edge sides, so each ball has eight disk spots.
Deleting the interiors of the eight disk spots from each ball boundary gives
a sphere with eight boundary components. These are exactly the components
of $H$ cut along the twelve curves. Capping their boundaries
produces the three spheres of the compression.
This argument uses an abstract handlebody bounded by $H$; it does
not assert that $S_0\times I$ embeds on either side of $H$ in the
ambient three-manifold.
\end{proof}

\begin{lemma}\label{lem:tencompression}
The ten curves obtained by omitting $Q_{b,0}$ and $Q_{b,1}$ from
$\{Q_{k,j}\}$ form a complete cut system on $H$. Their complement
is a connected sphere with twenty boundary circles, and compression
along them gives one two-sphere. Compression along all twelve
curves gives three two-spheres.
\end{lemma}
\begin{proof}
Cutting along all twelve curves gives the three eight-holed spheres
of Proposition~\ref{prop:multicurve}. Denote their
compressed spheres by $\mathcal S_j$, where the polygon on copy zero
has sheet $-j$. A lifted base polygon starting on sheet $r$ has oriented boundary
\[
a_r\,b_{r+1}\,a_r^{-1}\,b_r^{-1}\,
c_r\,d_r\,c_r^{-1}\,d_r^{-1}.
\]
Hence $b_r$ joins the polygon faces on sheets $r-1$ and $r$, whereas both sides of each $a,c,d$ edge occur on one face. The two sides of each $Q_b$ occur as follows:
\[
\begin{array}{c|cc}
 &\text{left sphere}&\text{right sphere}\\\hline
 Q_{b,0}&\mathcal S_1&\mathcal S_0\\
 Q_{b,1}&\mathcal S_2&\mathcal S_1\\
 Q_{b,2}&\mathcal S_0&\mathcal S_2
\end{array}
\]
Each side occurs once. For $k=a,c,d$, both sides of $Q_{k,j}$
belong to $\mathcal S_j$.
Restoring the two omitted curves joins the three planar regions
along the two edges of a tree. The result is connected, has Euler
characteristic $-18$, and has $24-4=20$ boundary circles. Hence its
genus is zero. Capping those twenty circles proves the assertion.

\end{proof}

\begin{corollary}
The twelve $Q$ classes span a primitive rank-ten Lagrangian in
$H_1(H;\mathbb Z)$.
\end{corollary}
\begin{proof}
The ten curves of Lemma~\ref{lem:tencompression} form a complete
cut system. Choosing dual curves crossing them once shows that
their span $L$ is primitive of rank ten. It is isotropic, hence
Lagrangian in the unimodular symplectic lattice $H_1(H;\mathbb Z)$ with its intersection pairing;
therefore $L^\perp=L$ integrally. The other two $Q$ curves are
disjoint from the cut system, so their classes lie in $L$.
\end{proof}

Write $B_2$ for the core disk of the base 2-handle and $\eta_j$ for
the core of a relative fiber 1-handle. Let $U_j$ denote the 3-handle
with core $B_2\times\eta_j$.
The eight sides of the lifted base polygon in
$\partial(B_2\times\eta_j)$ give the following ordered product faces:
\[
 Q_{a,j}^{+},\quad Q_{b,j-1}^{+},\quad Q_{a,j}^{-},\quad
 Q_{b,j}^{-},\quad Q_{c,j}^{+},\quad Q_{d,j}^{+},\quad
 Q_{c,j}^{-},\quad Q_{d,j}^{-}.
\]
The superscripts distinguish the two normal-disk sides. The positive $a$ side
changes the relative band index from $j$ to $j-1$; its inverse
changes it back. All indices are modulo three.
Thus $U_1$ has exactly one $Q_{b,0}$ face, while $U_2$ has none
and has exactly one $Q_{b,1}$ face. These are the intersections used in Proposition~\ref{prop:nineteen}.
The sphere of $U_2$ is disjoint from the first belt circle, which
permits the two cancellations in this order.
\begin{lemma}\label{lem:productspheres}
After attaching all relative 2-handles, including the two caps, and before attaching any relative 3-handle, the compression and product corner roundings can be chosen so that $\mathcal S_j$ is the attaching sphere of the 3-handle $U_j$ in the given decomposition, with its normal coordinate induced by the product structure.
Each side listed in the table contributes one geometric intersection
with the corresponding belt circle. Two sides of one product 2-handle
can contribute to the same sphere.
\end{lemma}
\begin{proof}
Retain the three polygon faces of the uncontracted lifted base graph.
The three handles $U_j$ are the base-closing-disk products of the relative fiber bands. The core $B_2\times\eta_j$ has two end faces, one on each copy, and the side $\partial B_2\times\eta_j$. Following the eight
oriented sides of the base polygon subdivides this side into eight
strips. In a product 2-handle use core coordinates $(s,v)$ and
normal coordinates $(t,u)$. A positive or negative occurrence of a
base band on $\partial B_2$ uses the parallel copy of the core disk at the
corresponding side of the normal disk. These are precisely the disks
inserted when $H$ is compressed along $Q$ with its surface framing.

The two relative cap attachments can be kept disjoint from this
surface: their base coordinate is at the centers of the vertex
patches, whereas the surface meets a relative 1-handle along
$u=0$, $x^2+y^2=\rho^2$, with $\rho>0$. Choose their normal
neighborhoods sufficiently small. Thus attaching those two caps
does not change the compression argument near $H$.

Before inserting those disks, the remaining surface is one polygon
face on each copy and eight rectangles in the gluing annuli. Each of the eight lateral strips has two end edges, one attached to each polygon face. These are the sixteen internal seams of this ten-face region. The product lane identifications along the doubled edge rectangles identify its boundary with the eight boundary circles of the region labeled by sheet $-j$ in Proposition~\ref{prop:multicurve}. Attaching these eight
parallel copies of the 2-handle core disks therefore recovers
$\partial(B_2\times\eta_j)$, face by face. The remaining coordinate
$u$ is the normal coordinate of the attaching sphere; the boundary gluing transports this
coordinate with the same sign convention as the squares.

In the outgoing boundary $D^2\times\partial D^2$ of a 2-handle,
the parallel core disk $D^2\times\{z\}$, with $z\in\partial D^2$,
meets the belt circle $\{0\}\times\partial D^2$ transversely in one point.
For each $Q_b$ the two disks lie in different labeled spheres.
The entries in the table therefore count transverse disk intersections.
\end{proof}

\begin{proposition}\label{prop:nineteen}
The marked symmetric sum $Z_1^{3,3}$ admits the relative product
handle decomposition with counts $(1,6,19,11,1)$.
\end{proposition}
\begin{proof}
Start after the left 0/1-handle cancellation, with counts
$(1,13,28,14,2)$. Order the handles by index as in the proof
of Theorem~\ref{thm:main}. For the interchanges with left 3-handles,
use the common exterior of the small inverse-surgery balls at their
belt points. Choose the balls away from the relative attaching data
and from the product-face intersections. The interchanges then
preserve those intersections. By Lemma~\ref{lem:productspheres}, the sphere of $U_1$
meets the belt circle of $Q_{b,0}$ once. Order this pair last among
the 2-handles and first among the 3-handles, respectively, and cancel
it in the marked product boundary. The sphere of $U_2$ is disjoint
from the sphere of $U_1$ and misses the first belt circle. Thus the
relative cancellation can be supported away from $U_2$ and its
single intersection with the belt circle of $Q_{b,1}$.
Cancel $Q_{b,1}/U_2$ in the same way. Carry all other 3-handle
attachments through both boundary identifications.
The counts are now $(1,13,26,12,2)$.

These 2/3 moves leave every other 2-handle attaching curve unchanged.
In particular, they remove none of the seven canceling 2-handles
in Proposition~\ref{prop:geometricseven}. Perform those seven
1/2 cancellations, carrying the remaining spheres, to obtain
$(1,6,19,12,2)$.
Finally turn this connected closed handle decomposition upside down.
Its two 0-handles are joined by its 1-handle graph: handles of index
at least two cannot connect distinct components. Cancel a spanning-tree
edge and dualize. This removes one 3-handle and one 4-handle, giving
the asserted counts. After the two 2/3 cancellations, the selected top cancellation
need not be the original one involving $U_0$.
\end{proof}

The nineteen surviving passage relations omit $Q_{b,0}$ and $Q_{b,1}$.

\section{Attaching the 3- and 4-handles}
Fix a gluing in Theorem~\ref{thm:main}, and let $X$ be the union of its handles of index at most two.
\begin{proposition}\label{prop:completion}
The boundary of $X$ is diffeomorphic to
$\#_{6}(S^1\times S^2)$. The manifold obtained from $X$ by attaching six 3-handles and
one 4-handle is unique up to diffeomorphism.
\end{proposition}
\begin{proof}
The given decomposition has six 3-handles and one 4-handle above $X$.
Turn their union upside down. It is one 0-handle with six
1-handles, hence is the standard four-dimensional 1-handlebody
$\natural_{6}(S^1\times B^3)$. Its boundary is
$\#_{6}(S^1\times S^2)$, proving the first assertion.
Every self-diffeomorphism of this boundary extends over the
1-handlebody by Laudenbach--Po\'enaru~\cite{LP}. The resulting closed manifolds are therefore diffeomorphic for
any two boundary identifications.
\end{proof}
\section{Framings under the boundary gluing}\label{sec:framings}
For the marked sum, the gluing map takes a framed attaching circle to
the image of its entire framing annulus. In the unreduced relative
decomposition, the twelve curves $Q_{k,j}$ have annuli on the surface
$H$ of Section~\ref{sec:twomore}. The two caps $\Theta_N,\Theta_S$
have normal disks in the base. On the incoming boundary use
$(v,e^{i\psi})\mapsto(f_1^{-1}(v),e^{-i\psi})$.
Extend this identification over the relative $1$-handles by their foot
parametrizations. The extension transports the product annuli and the
normal disks of the caps.

In the reduced decomposition of Theorem~\ref{thm:main}, reversing the
remaining absolute $3$-handle gives the first relative $1$-handle.
The seven dual $2$-handles attach at the resulting boundary level.
Write an absolute $2$-handle as $D_x^2\times D_y^2$. Reversal
exchanges its core and co-core, so the dual attaching circle and
an annulus specifying its framing are
\[
 \{0\}\times\partial D_y^2,\qquad
 [-\delta,\delta] e_1\times\partial D_y^2
 \ \subset\ D_x^2\times\partial D_y^2,
\]
where $e_1$ is a fixed unit vector in the $x$-disk.
This applies to $R_{1,2},R_{3,1},R_{3,2},R_{4,1},R_{4,2},H_N,H_S$.
In gluing the reduced pieces, first transport the feet of the relative
$1$-handle by the marked boundary identification. Its extension over
that handle carries the seven annuli with their attaching circles.

\section{Identity doubles of cyclic multisection complements}\label{sec:identity-doubles}
For a compact oriented manifold $Y$ with boundary, write
\[
 \mathcal D(Y)=Y\cup_{\mathrm{id}}(-Y).
\]
The identity is taken in the product boundary marking fixed in
Section~1. We determine this double from the flat bundle and
then describe the effect of the remaining 3-handle.

\subsection{The flat bundle and its double}

Retain the punctured sphere $P_p$, rotation $r_p$ and character
$\chi_p=-u_*\bmod p$ of Section~1; thus $\chi_p(a_1)=1$. Then
\[
 M_{g,p}=(\widetilde\Sigma_g\times P_p)/\pi_1(\Sigma_g),
 \qquad
 \gamma(x,z)=(\gamma x,r_p^{\chi_p(\gamma)}z).
\]
The north and south poles give sections. The boundary is
connected and is marked as $\Sigma_G\times S^1$, where
$G=1+p(g-1)$.

\begin{proposition}\label{prop:identity-bundle}
The identity double $\mathcal D(M_{g,p})$ is the flat
$\Sigma_{p-1}$-bundle over $\Sigma_g$ with monodromy the
doubled rotation $\widehat r_p$. In particular,
\[
 \mathcal D(M_{g,p})
 \cong(\Sigma_G\times\Sigma_{p-1})/(\Z/p).
\]
The action on $\Sigma_G$ is the deck action of the unbranched
cyclic cover, and the action on $\Sigma_{p-1}$ is
$\widehat r_p$. The diagonal action is free.
\end{proposition}

\begin{proof}
Double every fiber along its boundary, using the identity.
The double of $P_p$ is a closed surface. Since
$\chi(P_p)=2-p$, its double has Euler characteristic $4-2p$
and genus $p-1$. Rotation preserves the boundary gluing
and extends over the doubled fiber. Thus the total-space
double has exactly the stated monodromy.

Pull back over the cover of $\Sigma_g$ corresponding to
$\ker\chi_p$. The monodromy becomes trivial, and the total
space is $\Sigma_G\times\Sigma_{p-1}$. The deck action is
free on the first factor, hence free on the product.
All identifications preserve the identity gluing across the
original boundary.
\end{proof}

A fixed pole in either copy of $P_p$ gives a section of the
doubled bundle. With basepoint at that pole,
\[
 \pi_1\bigl(\mathcal D(M_{g,p})\bigr)
 \cong\pi_1(\Sigma_{p-1})\rtimes_{\widehat r_{p*}^{\,\chi_p}}
                \pi_1(\Sigma_g).
\]
Here the notation means that a base loop $\gamma$ acts by
$(\widehat r_{p*})^{\chi_p(\gamma)}$. Equivalently, van Kampen
gives the amalgam of two copies of $\pi_1(M_{g,p})$ over the
boundary group, using the same inclusion on both sides.

The base and fiber are aspherical, including the torus fiber
when $p=2$. The homotopy sequence of the bundle gives
$\pi_j(\mathcal D(M_{g,p}))=0$ for $j\ge2$. In particular these
identity doubles are aspherical.

\subsection{Integral homology}

Put $q=(g-1)(p-1)$. Lemma~\ref{lem:complement-homology} gives
\[
 H_1(M_{g,p};\Z)=\Z^{2g}\oplus\Z/p,\qquad
 H_2(M_{g,p};\Z)=\Z^{1+2q}\oplus\Z/p,\qquad H_3(M_{g,p};\Z)=0.
\]

\begin{proposition}\label{prop:identity-homology}
For $N=\mathcal D(M_{g,p})$,
\[
\begin{aligned}
 H_1(N;\Z)&=\Z^{2g}\oplus(\Z/p)^2,\\
 H_2(N;\Z)&=\Z^{2+4q}\oplus(\Z/p)^2,\\
 H_3(N;\Z)&=\Z^{2g},\\
 e(N)&=4(g-1)(p-2),\qquad \sigma(N)=0.
\end{aligned}
\]
Consequently $b_2^+(N)=b_2^-(N)=1+2q$.
\end{proposition}

\begin{proof}
Let $A=H_1(M_{g,p};\Z)$ and let
$i:H_1(\partial M_{g,p};\Z)\to A$ be the boundary map.
Since the boundary is connected, Mayer--Vietoris identifies
\[
 H_1(N;\Z)=(A\oplus A)/\{(i(z),-i(z))\}.
\]
The automorphism $(x,y)\mapsto(x+y,y)$ gives
\[
 H_1(N;\Z)\cong A\oplus\bigl(A/\operatorname{im}i\bigr).
\]
In the specified boundary marking, the surface columns map
to the pole section along the root cover and have no
meridian terms. Their base images generate
\[
 \langle p a_1,b_1,a_2,b_2,\ldots,a_g,b_g\rangle
 \subset H_1(\Sigma_g;\Z).
\]
The boundary meridian generates the $\Z/p$ summand of $A$.
Thus $A/\operatorname{im}i=\Z/p$, proving the first formula.

The boundary is a closed three-manifold, so
$e(N)=2e(M_{g,p})=4(g-1)(p-2)$. Poincare duality gives
$H_3(N;\Z)=H^1(N;\Z)=\Z^{2g}$. Hence the free rank of $H_2$
is $e(N)-2+4g=2+4q$. Its torsion is
$\operatorname{Ext}(H_1(N;\Z),\Z)=(\Z/p)^2$ by duality and
the universal coefficient theorem. The double admits the
orientation-reversing reflection exchanging the two halves.
Its signature is therefore zero.
\end{proof}

For every prime $\ell\mid p$, the Betti numbers are
\[
 (b_0,b_1,b_2,b_3,b_4)(N;\mathbb F_\ell)
 =(1,2g+2,6+4q,2g+2,1).
\]
The torsion in the adjacent integral homology groups accounts
for the additional mod-$\ell$ generators.

\subsection{The remaining three-handle}

Use the reduced decomposition of Theorem~\ref{thm:minimalcomplement},
\[
 M_{g,p}=V_{g,p}\cup h^3,\qquad
 (h_0,h_1,h_2,h_3)(M_{g,p})=(1,2g+1,3+2q,1).
\]
Thus $V_{g,p}$ is the part consisting of handles of indices
zero, one, and two. Let $S\subset\partial V_{g,p}$ be the
attaching two-sphere of $h^3$.

\begin{proposition}\label{prop:identity-surgery}
With the product normal framing at the seam,
\[
 \mathcal D(M_{g,p})
 \cong\bigl(\mathcal D(V_{g,p})\setminus
            \Int(S^2\times D^2)\bigr)
           \cup_{S^2\times S^1}(D^3\times S^1).
\]
Moreover, $[S]=p\lambda$ for a primitive class
$\lambda\in H_2(V_{g,p};\Z)$, up to orientation.
The same divisibility holds in
$H_2(\mathcal D(V_{g,p});\Z)$ modulo torsion.
\end{proposition}

\begin{proof}
Realize the double as $\partial(M_{g,p}\times I)$, after
rounding corners. The product of the four-dimensional
three-handle $D^3\times D^1$ with $I$ is a five-dimensional
three-handle $D^3\times D^2$. Its attachment changes the
boundary by replacing $S^2\times D^2$ with $D^3\times S^1$.
This is the boundary surgery associated to a 3-handle~\cite{AkBook}.
The normal plane has one coordinate normal to $S^2$ in
$\partial V_{g,p}$ and one across the doubled seam.

The two-handlebody has free $H_2$. The handle chain
boundary of the sole three-handle is injective since
$H_3(M_{g,p};\Z)=0$. Its image lies in the free group
$H_2(V_{g,p};\Z)$ and its quotient is
$H_2(M_{g,p};\Z)$, whose torsion is exactly $\Z/p$.
Smith normal form therefore gives $[S]=p\lambda$ with $\lambda$
primitive. The folding map
$\mathcal D(V_{g,p})\to V_{g,p}$ is a retraction on either half,
so inclusion is split injective on homology. Primitivity of
$\lambda$ is preserved modulo torsion.
\end{proof}

The sphere is divisible by $p$, so it is already detected by
integral homology in the two-handlebody double. Its surgery
changes
\[
 \begin{array}{c|cc}
 &\mathcal D(V_{g,p})&\mathcal D(M_{g,p})\\ \hline
 H_1&\Z^{2g}\oplus\Z/p&\Z^{2g}\oplus(\Z/p)^2\\
 b_2&4+4q&2+4q\\
 e&4(g-1)(p-2)+2&4(g-1)(p-2)
 \end{array}
\]
To obtain the first column, the boundary of a two-handlebody
surjects on its fundamental group, as follows from its
relative dual handle decomposition. Mayer--Vietoris then
gives $H_1(\mathcal D(V_{g,p}))=H_1(V_{g,p})$.
The second column follows from Proposition~\ref{prop:identity-homology}.

\begin{corollary}\label{cor:identity-minimal}
The identity double $\mathcal D(M_{g,p})$ admits a handle
decomposition with counts
\[
 (h_0,h_1,h_2,h_3,h_4)=(1,2g+2,6+4q,2g+2,1).
\]
These counts are simultaneously minimal in every index.
\end{corollary}
\begin{proof}
Glue the reduced absolute decomposition to its reversed relative
decomposition and order the handles as in the proof of
Theorem~\ref{thm:main}. The counts are
\[
 (1,2g+1,3+2q,1,0)+(0,1,3+2q,2g+1,1).
\]
They agree with the mod-$\ell$ Betti numbers for every prime
$\ell\mid p$, proving minimality in every index.
\end{proof}

\subsection{The degree-three example}

\AlphaInDouble

For $(g,p)=(2,3)$ the root cover has genus four and the
doubled punctured sphere has genus two. Therefore
\[
 \mathcal D(M_{2,3})\cong(\Sigma_4\times\Sigma_2)/(\Z/3),
 \qquad
 \pi_1(\mathcal D(M_{2,3}))\cong
       \pi_1(\Sigma_2)\rtimes\pi_1(\Sigma_2),
\]
with the action given by the doubled order-three rotation
on the first surface group. Its integral homology is
\[
 H_1=\Z^4\oplus(\Z/3)^2,\quad
 H_2=\Z^{10}\oplus(\Z/3)^2,\quad H_3=\Z^4.
\]
It has $e=4$, $\sigma=0$, $b_2^+=b_2^-=5$, and handle
counts $(1,6,14,6,1)$. The rational first Betti number is
four; the first Betti number over $\mathbb F_3$ is six.
The remaining three-handle attaches along a sphere of
class $3\lambda$ in $\mathcal D(V_{2,3})$. Its sphere surgery gives
the additional $\Z/3$ in $H_1$.

\SlidesInDouble

Orient the three product cells $\mathsf T_j$ by the base orientation
and the intervals from north to south. In their sum the lateral faces
cancel in pairs, and the two end faces give
$\partial\sum_{j=0}^2\mathsf T_j=3(H_S-H_N)$ in the product cellular
chains. After the two upper cancellations the sum projects to the
remaining $3$-cell with coefficient one. The lower cancellations retain
both closing cells, so $\lambda=[H_S-H_N]$ in the reduced basis.
\ifshowplates
The dark violet curve labeled $R_{3,1}$ in \plateref{2} becomes the curve
$\alpha$ of \plateref{5}. Its reduced word is $[c,x]$
(Proposition~\ref{prop:piecefive}). Capping its core by a $2$-chain in
the $1$-handlebody gives the cellular cycle $R_{3,1}$. The only
nonzero boundary among the seven retained $2$-cells is
$\partial R_{1,2}=3x$. Thus $R_{3,1}$ and $H_S-H_N$ are distinct
primitive classes in $H_2(V_{2,3};\Z)$.
The label $3\alpha$ in \plateref{6} records the three slides over the
violet attaching circle.
\fi

The reflection of the identity double exchanges its two halves.
It is different from the fake-quadric gluings $Z_m^{3,3}$: these
have $b_1=0$, whereas $b_1(\mathcal D(M_{2,3}))=4$.
The equality of their handle counts does not identify the manifolds.

One can also start before the upper cancellations. After canceling $C_0$
with a pole $0$-handle, the part $W_{2,3}$ of index at most two has
counts $(1,10,14)$. Its double has counts $(1,10,28,10,1)$.
Apply the boundary surgery of Proposition~\ref{prop:identity-surgery}
at each of the three product spheres of Lemma~\ref{lem:absolute-product-pivots},
transporting the remaining spheres at each step. This gives
$\mathcal D(M_{2,3})$. Starting with $V_{2,3}$ instead requires only
the surgery along the sphere of class $3\lambda$.

\appendix
\section{An integral homology check}\label{app:homology}
We compute the first homology of the marked sum independently of the passage presentation. In the ordered boundary basis
$(A_0,B_0,A_1,B_1,A_2,B_2,A_3,B_3)$ with the torus marking of Section~1, the surface part of the inclusion into either complement is
\[
J=\begin{pmatrix}
3&0&0&0&0&0&0&0\\
0&1&0&0&0&0&0&0\\
0&0&1&0&1&0&1&0\\
0&0&0&1&0&1&0&1
\end{pmatrix}.
\]
Here $A_0$ projects to $a^3$, $B_0$ to $b$, and the remaining three pairs project to conjugates of $(c,d)$. The product normal-circle marking gives no meridian terms in these surface columns.

Write $S=(f_1)_*$, with the permutation and blocks specified in Section~1. The surface part of the Mayer--Vietoris map is
\[
\mathcal A=\begin{pmatrix}J\\-JS\end{pmatrix}.
\]
Let $a,b,c,d$ and $A,B,C,D$ denote the left and right base homology generators. The eight columns of $\mathcal A$ give the relations
\[
\begin{array}{llll}
3a-C,&b-C-D,&c-3A,&d-3A-B,\\
c-C,&d+C-D,&c-C-D,&d-D.
\end{array}
\]
Subtracting the fifth relation from the seventh gives $D=0$. The eighth and sixth then give $d=C=0$, followed by $c=b=0$. The third and fourth give $3A=0$ and $B=0$, while the first gives $3a=0$. These coefficient-one eliminations leave two independent generators of order three. Thus
\[
\operatorname{coker}\mathcal A\cong(\Z/3)^2.
\]

In each complement the meridian represents a peripheral generator
of the fiber coinvariants, so it generates a summand of order three.
Write $t,s$ for these two classes. Normal-circle reversal gives the relation $t+s=0$, independently of the surface columns. The map on $H_0$ in Mayer--Vietoris is injective because the pieces and their common boundary are connected. Consequently
\[
H_1(Z_1^{3,3};\Z)\cong(\Z/3)^3.
\]
The product normal-circle convention is essential here: a surface-dependent circle twist could add meridian terms to the surface columns.

\section{The connecting cancellation}\label{app:polar-merge}
The 1-handle $C_0$ joins the two pole 0-handles. In the matched
product charts, smooth its attaching feet to round 3-balls and
carry every incident ribbon through this isotopy. Each pole
boundary with its foot removed is a 3-ball; identify these balls
with opposite hemispheres of one $S^3$, using the prescribed foot
identification and compatible collars. This realizes the 0/1-handle
cancellation. For $M_{2,3}$ it joins the eight product passages through $C_0$.
Transport each attaching curve and its framing parallel by this
same boundary diffeomorphism, or equivalently carry its normal
vector by the derivative. The remaining feet retain their paired-ball parametrizations.

\section*{Acknowledgments}
The second author thanks Sai-Kee Yeung, Doug Park, and S\"umeyra Sakall{\i}
for helpful discussions about this work.

For earlier constructions of small four-manifolds, see the second author's
papers~\cite{AkhGok,AkhSmall} and his joint work with B.~Doug Park~\cite{APsmall,APodd}.
In~\cite[\S\,3]{APodd}, a two-strand braid gives a symplectic torus in $T^4$.
In his G\"okova proceedings paper~\cite[\S\,3]{AkhBraided}, the second author
computed the braid words for the branched covers $M_K\times S^1\to T^2\times S^2$,
where $M_K$ is zero surgery on the trefoil or the figure-eight knot.

OpenAI's preprint~\cite{OAI} announces a disproof of the smooth four-dimensional
Poincar\'e conjecture using Khovanov homology to detect exotic four-spheres.
The second author observed that a Dehn twist about a curve enclosing two holes
of a four-holed sphere occurs both in the second author's degree-four Stein
filling with $m=1$~\cite[\S\,5]{Stein} and in OpenAI's bundle over a pair of
pants~\cite[\S\,2.1]{OAI}. The other generator rotates all four holes in the
Stein filling and exchanges two by a half-twist in OpenAI's bundle.
The December~4 preprint does not cite the Stein filling paper~\cite{Stein}.

The first and third authors were supported by the Scientific and Technological Research Council of T\"urkiye (T\"UB\.ITAK) under the 2232-A International Fellowship for Outstanding Researchers Program (Project No: 124C520).

The authors used LLM to check the grammar and proofreading of the manuscript. All mathematical ideas are the authors’ own. The authors have carefully checked the arguments and take full responsibility for the mathematical content.

\end{document}